\documentclass[11pt,letterpaper]{article}
\usepackage[margin=1in]{geometry}
\usepackage[T1]{fontenc}
\usepackage{lmodern}
\usepackage{tikz}
\usepackage{amsmath,amssymb,mathtools,amsthm}
\usepackage[title]{appendix}
\usepackage{microtype}
\usepackage[hidelinks]{hyperref}
\usepackage{caption}
\numberwithin{equation}{section}
\AddToHook{env/appendices/begin}{}
\theoremstyle{plain}
\newtheorem{theorem}{Theorem}[section]
\newtheorem{proposition}[theorem]{Proposition}
\newtheorem{lemma}[theorem]{Lemma}
\newtheorem{corollary}[theorem]{Corollary}

\theoremstyle{definition}
\newtheorem{definition}[theorem]{Definition}

\theoremstyle{remark}
\newtheorem{remark}[theorem]{Remark}
\newcommand{\E}{\mathbb E}
\newcommand{\Prob}{\mathbb P}
\newcommand{\Z}{\mathbb Z}
\newcommand{\R}{\mathbb R}
\newcommand{\U}{\mathcal U}
\newcommand{\one}{\mathbf 1}
\newcommand{\papertitle}{Eventual monotonicity of the speed of random walks
with nonaxial bias on dynamical percolation}

\title{\papertitle}
\hypersetup{pdftitle={\papertitle},pdfauthor={}}
\author{
  Jingze Yang\textsuperscript{1}
  and Xingzhou Wang\textsuperscript{2}\\[0.5em]
  \small\textsuperscript{1}Department of Mathematics, North Carolina State University\\
  \small\textsuperscript{2}Department of Statistics, North Carolina State University\\[0.3em]
  \small\texttt{jyang76@ncsu.edu},
  \small\texttt{xwang268@ncsu.edu}
}
\date{}
\begin{document}
\interdisplaylinepenalty=10000\relax
\maketitle

\begin{abstract}
For a random walk on dynamical percolation, changing the bias
direction alone can reverse the eventual monotonicity of the
projected speed.
We answer Question~1.5 of Andres, Gantert, Schmid and
Sousi~\cite{AGSS2024} on nonaxial bias.
For every bias direction on $\mathbb Z^d$, $d\ge2$, our
explicit finite criterion determines whether the projected
speed is eventually strictly increasing or strictly decreasing
in the bias strength $\lambda$.
We obtain a corresponding criterion for the Euclidean norm
of the velocity.
On $\mathbb Z^2$ with refresh rate $1$ and open-edge
probability $1/2$, consider bias along $(1,r)$ with $0<r<1$.
For every $\lambda>0$, $e_1$ is the most likely direction
of an attempted step. Yet the projected speed is eventually
strictly increasing in $\lambda$ for $r\le1/3$ and eventually
strictly decreasing for $r>1/3$.
Using regeneration, we expand the velocity in the relative
weights of the attempt directions.
For each $n\ge1$, we compute all Taylor coefficients through
total degree $n$ exactly using a finite-state Markov chain.
The chain retains the state of a queried edge only while both
endpoints remain in the $\ell^1$-ball of radius $n+1$ centered
at the walker.
For the projected speed, the required order of expansion is
bounded in terms of $d$ alone. A second-order expansion
suffices unless all coordinates of the bias direction have
the same absolute value.
\end{abstract}



\section{Introduction}\label{sec:introduction}

\subsection{Motivation}

Consider a biased random walk on $\Z^d$, $d\ge2$, in a
dynamical percolation environment. Let $\ell\in\R^d$ with
$\|\ell\|_2=1$ denote the direction of the bias and
$\lambda\ge0$ its strength. At each attempt, the walker
chooses a direction $u\in\U=\{\pm e_1,\ldots,\pm e_d\}$
with probability $q_u(\lambda)$. By \eqref{eq:tilt},
\[
 \frac{q_u(\lambda)}{q_v(\lambda)}
 =e^{\lambda\ell\cdot(u-v)},\qquad u,v\in\U.
\]
Thus increasing $\lambda$ favors $u$ over $v$ whenever
$\ell\cdot u>\ell\cdot v$. In particular, if
$\ell\cdot u=\max_{v\in\U}\ell\cdot v$, then
\[
 q_u'(\lambda)
 =q_u(\lambda)\sum_{v\in\U}q_v(\lambda)
   \ell\cdot(u-v)>0.
\]
If the walker attempts to cross a closed edge in direction $u$,
it remains at its current site. The probability that it tries
the same edge on its next attempt is therefore $q_u(\lambda)$,
which is strictly increasing in $\lambda$ whenever $u$ maximizes
$\ell\cdot u$.

Let $v_\ell(\lambda)$ denote the projected speed in the
direction of the bias. On $\Z^2$, fix the refresh rate
$\mu=1$ and the open-edge probability $p=1/2$.
For both $\ell=(4,1)/\sqrt{17}$ and $\ell=(2,1)/\sqrt{5}$,
$e_1$ is the unique maximizer of $\ell\cdot u$ over $u\in\U$.
Yet Theorem~\ref{thm:oriented} gives
\[
 v_{(4,1)/\sqrt{17}}'(\lambda)
 >0>
 v_{(2,1)/\sqrt{5}}'(\lambda)
 \qquad\text{for all sufficiently large }\lambda.
\]
How can one determine the eventual sign of $v_\ell'(\lambda)$
from $(\ell,\mu,p)$?
\subsection{Main results}

\theoremstyle{definition}
\newtheorem*{speedintrodef}{Definition}
\theoremstyle{remark}

\begin{speedintrodef}
Fix $d\ge2$, $\mu>0$, $p\in(0,1)$ and $\ell\in\R^d$
with $\|\ell\|_2=1$.

\begin{enumerate}
\renewcommand{\labelenumi}{\textup{(\alph{enumi})}}

\item \textit{Environment and walk.}
Let
\[
 E(\Z^d)=\bigl\{\{x,y\}:x,y\in\Z^d,\ \|x-y\|_1=1\bigr\}
\]
be the set of nearest-neighbor edges of $\Z^d$.
The environment at time $t$ is
\[
 \eta_t=(\eta_t(e))_{e\in E(\Z^d)}
 \in\{0,1\}^{E(\Z^d)},
\]
where $1$ denotes an open edge and $0$ a closed edge.
Each edge has a rate-$\mu$ Poisson clock. Its state is sampled
from $\operatorname{Bernoulli}(p)$ at time zero and resampled
from the same distribution at each ring of its clock.

Let $0<t_1<t_2<\cdots$ be the attempt times of a rate-one
Poisson process and let $(U_i)_{i\ge1}$ be i.i.d.\ directions
with law $q$ on $\U$. All Poisson processes, Bernoulli draws
and direction marks are mutually independent.
The walk starts at $X_0=0$, is constant between attempts
and satisfies
\[
 \mathfrak{e}_i=\{X_{t_i-},X_{t_i-}+U_i\},\qquad
 X_{t_i}=X_{t_i-}+\eta_{t_i-}(\mathfrak{e}_i)U_i,
 \qquad i\ge1.
\]

\item \textit{Bias and speed.}
For $\lambda\ge0$, define the biased attempt law
$q(\lambda)=(q_u(\lambda))_{u\in\U}$ by
\begin{equation}\label{eq:tilt}
 q_u(\lambda)
 =\frac{e^{\lambda\ell\cdot u}}
        {\sum_{w\in\U}e^{\lambda\ell\cdot w}},
 \qquad u\in\U.
\end{equation}
For any attempt law $q$ on $\U$, let $\Prob_q$ denote the
joint law of the environment and the walk.
By Proposition~\ref{prop:copy-regeneration-speed}, there exists
a deterministic velocity $V(q)\in\R^d$ such that
\[
 \lim_{t\to\infty}\frac{X_t}{t}=V(q)
 \qquad \Prob_q\text{-a.s.}
\]
Set $F(q)=\ell\cdot V(q)$. The projected and Euclidean speeds
are, respectively,
\[
 v_\ell(\lambda)=F(q(\lambda)),
 \qquad
 \|V(q(\lambda))\|_2.
\]

\item \textit{Projection gaps.}
Set
\begin{equation}\label{eq:notation}
 \begin{gathered}
 a=\max_{u\in\U}\ell\cdot u=\|\ell\|_\infty,\qquad
 A=\{u\in\U:\ell\cdot u=a\},\qquad k=|A|,\\
 \delta_u=a-\ell\cdot u\quad(u\notin A),\qquad
 \delta_*=\min_{u\notin A}\delta_u>0.
 \end{gathered}
\end{equation}

\item \textit{Relative weights.}
For $z=(z_u)_{u\notin A}\in[0,\infty)^{\U\setminus A}$, set
\begin{equation}\label{eq:normalized}
 D(z)=k+\sum_{u\notin A}z_u,\qquad
 q_u(z)=
 \begin{cases}
  1/D(z),   & u\in A,\\
  z_u/D(z), & u\notin A.
 \end{cases}
\end{equation}
Set $z(\lambda)=(e^{-\lambda\delta_u})_{u\notin A}$.
Then \eqref{eq:tilt} gives
\[
 q_u(\lambda)
 =\frac{e^{-\lambda(a-\ell\cdot u)}}{D(z(\lambda))}
 =q_u(z(\lambda))
 \xrightarrow[\lambda\to\infty]{}
 q_u^\infty:=\frac{\one_{\{u\in A\}}}{k}.
\]

\item \textit{Grouped coefficients.}
For an integer $n\ge1$, consider the walk with attempt law
$q(z)$ that discards an edge record as soon as either endpoint
leaves the $\ell^1$-ball of radius $n+1$ centered at the walker
(Definition~\ref{def:finite-window}). Denote its velocity by
$W_n(z)$ (Proposition~\ref{prop:window-stationary-velocity}).

For $\nu\in\mathbb N_0^{\U\setminus A}$, write
\[
 |\nu|=\sum_{u\notin A}\nu_u,\qquad
 \nu\cdot\delta=\sum_{u\notin A}\nu_u\delta_u,\qquad
 z^\nu=\prod_{u\notin A}z_u^{\nu_u}.
\]
Since $z(\lambda)^\nu=e^{-\lambda\nu\cdot\delta}$, we group
the Taylor coefficients of $\ell\cdot W_n(z)$ at $z=0$
by the exponent $\beta=\nu\cdot\delta$. For
$0<\beta\le n\delta_*$, define
\begin{equation}\label{eq:group-main}
 C_\beta^{(n)}
 =\sum_{\substack{|\nu|\le n\\ \nu\cdot\delta=\beta}}
   [z^\nu]\bigl(\ell\cdot W_n(z)\bigr).
\end{equation}
The degree restriction omits no terms, since
\[
 \nu\cdot\delta=\beta\le n\delta_*
 \quad\Longrightarrow\quad
 |\nu|\le\frac{\nu\cdot\delta}{\delta_*}
 =\frac{\beta}{\delta_*}\le n.
\]

\end{enumerate}
\end{speedintrodef}

\begin{theorem}\label{thm:main}
At stage $n=1,2,\ldots$, examine the coefficients
$C_\beta^{(n)}$ defined in \eqref{eq:group-main} in increasing
order of the distinct exponents
\[
 (n-1)\delta_*<\beta=\nu\cdot\delta\le n\delta_*,
 \qquad \nu\in\mathbb N_0^{\U\setminus A}.
\]
Stop at the first nonzero coefficient.

The test terminates after finitely many stages, each requiring
only finite-dimensional linear algebra and exact comparisons.
Let $n_0$ be the stopping stage and $\beta_0$ the corresponding
exponent. Then
\[
 n_0=\left\lceil\frac{\beta_0}{\delta_*}\right\rceil,
 \qquad
 C_{\beta_0}^{(n)}=C_{\beta_0}^{(n_0)}=:C\ne0
 \quad(n\ge n_0),
\]
and
\begin{equation}\label{eq:main-asymptotic}
 v_\ell'(\lambda)
 =-\beta_0 C e^{-\lambda\beta_0}
  +o(e^{-\lambda\beta_0})
 \qquad(\lambda\to\infty).
\end{equation}
In particular, $v_\ell$ is eventually strictly increasing
if $C<0$ and eventually strictly decreasing if $C>0$.
\end{theorem}

\begin{corollary}\label{cor:semialg}
Fix $d$ and $\ell$, and set $\mathcal D=(0,\infty)\times(0,1)$.
One can construct polynomials $P_1,\ldots,P_b\in\R[\mu,p]$
with no common zero in $\mathcal D$ such that, for each
$\sigma\in\{-1,1\}$,
\[
\begin{aligned}
 &\bigl\{(\mu,p)\in\mathcal D:
   \exists\,\lambda_0\ge0\ \forall\,\lambda\ge\lambda_0,\quad
   \sigma v_\ell'(\lambda)>0\bigr\}\\
 &\quad=\bigcup_{j=1}^b
   \bigl\{(\mu,p)\in\mathcal D:
   P_i(\mu,p)=0\ (1\le i<j),\quad
   \sigma P_j(\mu,p)<0\bigr\}.
\end{aligned}
\]
In particular, both regions are semialgebraic.
\end{corollary}

In Section~\ref{sec:sign}, we prove Theorem~\ref{thm:main}
and Corollary~\ref{cor:semialg} and give the corresponding
test for the Euclidean speed (Corollary~\ref{cor:norm}).
For real algebraic inputs given in exact form, all required
arithmetic operations and comparisons can be performed exactly.
For arbitrary real inputs, we assume exact arithmetic and
sign tests in the ordered field generated by the inputs.

When $k<d$, set
\[
 r(\ell)=\frac1a\max_{i:\,|\ell_i|<a}|\ell_i|.
\]
By Corollary~\ref{cor:joint}, for all sufficiently large
$\lambda$,
\[
 v_\ell'(\lambda)
 \begin{cases}
  >0, & r(\ell)\le\rho_k(\mu,p),\\
  <0, & r(\ell)>\rho_k(\mu,p),
 \end{cases}
\]
where $\rho_k$ is defined in \eqref{eq:rho-k}.
For $k=1$ and $r(\ell)>0$, Theorem~\ref{thm:oriented}
gives the explicit threshold
\[
 \rho_1(\mu,p)=\frac{\mu^2-p(1-p)}{(\mu+1-p)^2}.
\]
This explains the opposite signs in the opening example,
since
\[
 r\left(\frac{(4,1)}{\sqrt{17}}\right)
 =\frac14<\rho_1(1,1/2)=\frac13<\frac12
 =r\left(\frac{(2,1)}{\sqrt5}\right).
\]

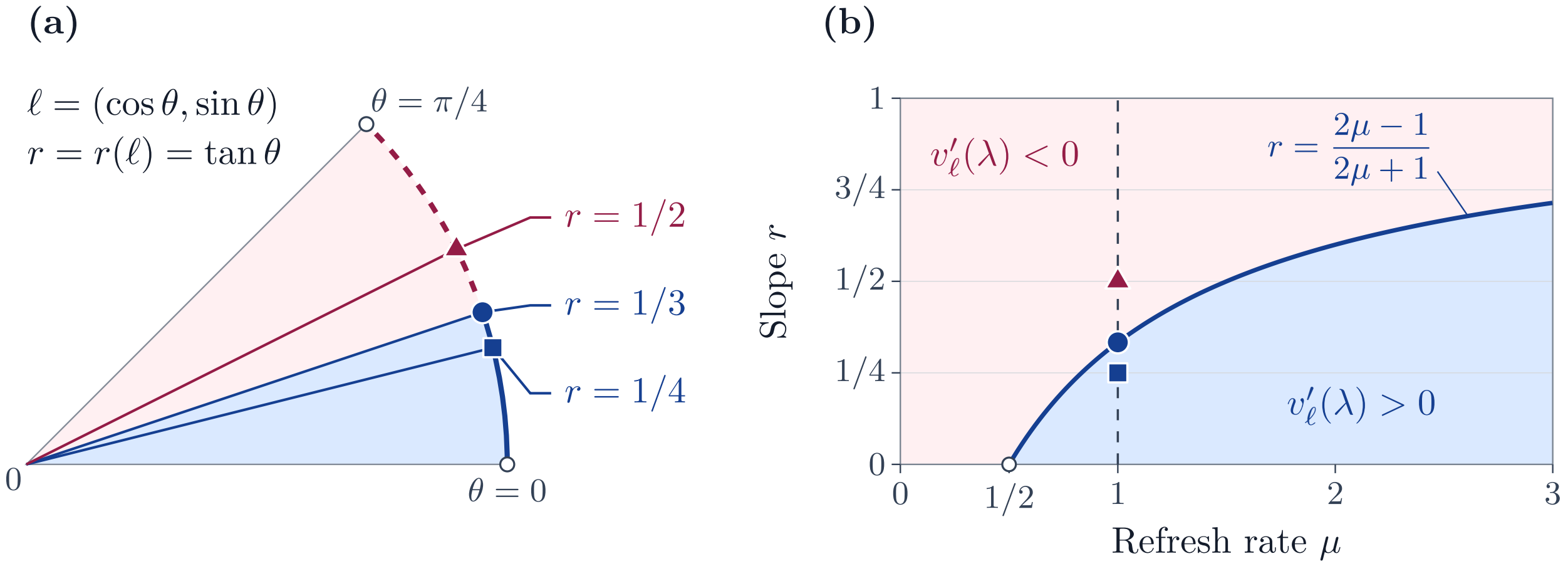
\begin{figure}[htbp]
\centering
\definecolor{phasePos}{HTML}{153F91}
\definecolor{phaseNeg}{HTML}{941C46}
\definecolor{phaseInk}{HTML}{141C2B}
\definecolor{phaseGray}{HTML}{334155}
\definecolor{shadePos}{HTML}{DAE9FF}
\definecolor{shadeNeg}{HTML}{FFF0F2}
\resizebox{\linewidth}{!}{\begin{tikzpicture}[
  font=\small,
  text=phaseInk,
  panel/.style={
    anchor=base west,
    inner sep=0pt,
    font=\small\bfseries
  },
  note/.style={
    font=\footnotesize,
    text=phaseGray,
    inner sep=1pt
  },
  open point/.style={
    draw=phaseGray,
    fill=white,
    line width=.55pt
  },
  symbol stroke/.style={
    draw=white,
    line width=.6pt,
    line join=round
  },
  low/.pic={
    \filldraw[symbol stroke,fill=phasePos]
      (-2.6pt,-2.6pt) rectangle (2.6pt,2.6pt);
  },
  mid/.pic={
    \filldraw[symbol stroke,fill=phasePos]
      (0,0) circle (3pt);
  },
  high/.pic={
    \filldraw[symbol stroke,fill=phaseNeg]
      (90:3.9pt)--(210:3.9pt)--(330:3.9pt)--cycle;
  }
]

\node[panel] at (0,4.12) {(a)};
\node[panel] at (7.60,4.12) {(b)};

\def\Rad{4.60}
\pgfmathsetmacro{\critang}{atan(1/3)}

\coordinate (O) at (0,0);
\coordinate (A) at (0:\Rad);
\coordinate (B) at (45:\Rad);
\coordinate (C) at (\critang:\Rad);

\fill[shadePos]
  (O)--(A) arc (0:\critang:\Rad)--cycle;
\fill[shadeNeg]
  (O)--(C) arc (\critang:45:\Rad)--cycle;

\draw[phaseGray!60] (A)--(O)--(B);
\draw[phasePos,line width=1.4pt]
  (A) arc (0:\critang:\Rad);
\draw[phaseNeg,line width=1.4pt,dashed]
  (C) arc (\critang:45:\Rad);

\foreach \den/\id/\col/\yy in
  {4/low/phasePos/.68,
   3/mid/phasePos/1.52,
   2/high/phaseNeg/2.36}{
  \coordinate (P) at ({atan(1/\den)}:\Rad);
  \draw[\col,line width=.7pt]
    (O)--(P)--(4.82,\yy)--(5.02,\yy);
  \pic at (P) {\id};
  \node[text=\col,anchor=west,inner sep=0pt]
    at (5.14,\yy) {$r=1/\den$};
}

\foreach \pt in {A,B}
  \draw[open point] (\pt) circle (1.9pt);

\node[note,below] at (4.6,-.09) {$\theta=0$};
\node[note,above right] at (B) {$\theta=\pi/4$};
\node[note,below left] at (O) {$0$};

\node[anchor=west,inner sep=0pt] at (0,3.43)
  {$\ell=(\cos\theta,\sin\theta)$};
\node[anchor=west,inner sep=0pt] at (0,2.96)
  {$r=r(\ell)=\tan\theta$};

\begin{scope}[shift={(8.36,0)},x=2.08cm,y=3.5cm]

  \def\phasecurve{
    plot[domain=.5:3,samples=126,variable=\t]
      (\t,{(2*\t-1)/(2*\t+1)})
  }

  \fill[shadeNeg] (0,0) rectangle (3,1);
  \fill[shadePos]
    (.5,0) \phasecurve --(3,0)--cycle;

  \foreach \h in {.25,.5,.75}
    \draw[phaseGray!20,line width=.25pt]
      (0,\h)--(3,\h);

  \draw[phaseGray!65] (0,0) rectangle (3,1);
  \draw[phaseGray,line width=.6pt,dashed]
    (1,0)--(1,1);
  \draw[phasePos,line width=1.2pt] \phasecurve;

  \foreach \v/\lab in {0/0,.5/{1/2},1/1,2/2,3/3}{
    \draw[phaseGray] (\v,0)--++(0,-.024);
    \node[note,anchor=north]
      at (\v,-.039) {$\lab$};
  }

  \foreach \v/\lab in
    {0/0,.25/{1/4},.5/{1/2},.75/{3/4},1/1}{
    \draw[phaseGray] (0,\v)--++(-.04,0);
    \node[note,anchor=east]
      at (-.048,\v) {$\lab$};
  }

  \node[rotate=90] at (-.57,.5) {Slope $r$};
  \node[anchor=north,inner sep=0pt]
    at (1.5,-.17) {Refresh rate $\mu$};

  \node[text=phaseNeg] at (.48,.84)
    {$v_\ell'(\lambda)<0$};
  \node[text=phasePos] at (2.12,.16)
    {$v_\ell'(\lambda)>0$};

  \node[text=phasePos,font=\footnotesize] at (2.07,.86)
    {$\displaystyle r=\frac{2\mu-1}{2\mu+1}$};
  \draw[phasePos]
    (2.47,.80)--(2.61,{(2*2.61-1)/(2*2.61+1)});

  \draw[open point] (.5,0) circle (1.85pt);
  \pic at (1,.25) {low};
  \pic at (1,{1/3}) {mid};
  \pic at (1,.5) {high};

\end{scope}
\end{tikzpicture}}
\caption{Eventual sign of $v_\ell'(\lambda)$ for $d=2$ and $p=1/2$.
(a) For $\mu=1$ and $0<\theta<\pi/4$, the solid and dashed arcs
indicate eventual increase and decrease, respectively.
(b) For $\mu>0$ and $0<r<1$, the derivative is eventually positive
if $r\le(2\mu-1)/(2\mu+1)$ and eventually negative otherwise.
The symbols on the dashed line $\mu=1$ match those in (a)}
\label{fig:projected-speed-phase}
\end{figure}

Figure~\ref{fig:projected-speed-phase} shows how the threshold
varies with $\mu$ at $p=1/2$. At $\mu=1$, the direction
$\ell=(3,1)/\sqrt{10}$ satisfies $r(\ell)=\rho_1(1,1/2)=1/3$,
so $v_\ell'(\lambda)>0$ for all sufficiently large $\lambda$.

When $k=d$, symmetry under coordinate reflections allows us to
use the same polynomials in Corollary~\ref{cor:semialg} for all
$\ell\in\{\pm d^{-1/2}\}^d$.
By Corollary~\ref{cor:joint}, the stopping stage $n_0$ in
Theorem~\ref{thm:main} satisfies
\[
 n_0\le n_d,\qquad k<d\ \Longrightarrow\ n_0\le2,
\]
where $n_d$ depends only on $d$. Appendix~\ref{sec:cutoff} gives
an explicit upper bound on $n_0$ in terms of $(d,\ell,\mu,p)$.

\subsection{Relation to earlier work}

Harrison and Zwanzig \cite{HZ1985} used an effective-medium
approximation to study lattice diffusion with bond transition
rates that switch between two values.
Our environment is the dynamical bond percolation process
studied by H\"aggstr\"om, Peres and Steif
\cite[pp.~503--504]{HPS1997}, with time rescaled by
$t\mapsto\mu t$.

For $0<\mu\le1$, Peres, Stauffer and Steif
\cite[Theorem~3.1]{PSS2015} proved an annealed invariance
principle for the unbiased walk on $\Z^d$ starting from
an arbitrary edge configuration.
On finite graphs, Hermon and Sousi \cite[Section~3]{HS2020}
tracked queried edges and their copies in an auxiliary set.
Each return of this set to $\varnothing$ marks a regeneration
time.

Andres, Gantert, Schmid and Sousi \cite[Section~2]{AGSS2024}
adapted this construction to axial bias. For $d\ge2$, they
proved that the speed is eventually strictly increasing when
$\mu^2>p(1-p)$ and eventually strictly decreasing when
$\mu^2<p(1-p)$ \cite[Theorem~1.3]{AGSS2024}.
By coupling walks with biases $\lambda$ and $\lambda+\varepsilon$
over a common regeneration cycle, Olzhabayev and Schmid
\cite[Section~2.2, Lemma~2.2]{OS} obtained asymptotic expansions of the
speed and its derivative to arbitrary finite order in
$e^{-\lambda}$. For $d\ge2$, they proved eventual strict
increase on the critical curve $\mu^2=p(1-p)$
\cite[Theorem~1.4]{OS}.

Andres et al.~\cite[Question~1.5]{AGSS2024} asked for an
explicit criterion to determine whether the speed is eventually
increasing under nonaxial bias.
In this setting, the projection gaps $\delta_u$ need not be
commensurable. Moreover, since
$z(\lambda)^\nu=e^{-\lambda\nu\cdot\delta}$, distinct monomials
can contribute to the same exponential term, and their
coefficients may cancel.
Proposition~\ref{prop:jets} identifies the Taylor coefficients
of $V(q(z))$ through total degree $n$ with those of $W_n(z)$.
Theorem~\ref{thm:main} shows that the test terminates after
finitely many stages and that the first nonzero grouped
coefficient determines the eventual sign of $v_\ell'(\lambda)$.
Corollary~\ref{cor:norm} gives the corresponding criterion
for the Euclidean speed.

Couillard studied a normalized variable-speed random walk
among bounded dynamical conductances. For
$\operatorname{Bernoulli}(p)$ conductances, her model reduces
to ours with $\ell=e_1$
\cite[arXiv v2, Definition~11 and Remark~14]{Couillard}.
For $d\ge2$, she computed the coefficient of $e^{-\lambda}$
in the large-bias expansion of the speed and proved that the
speed is eventually strictly increasing if this coefficient
is negative and eventually strictly decreasing if it is positive
\cite[arXiv v2, Corollary~22, Lemma~23 and Theorem~33]{Couillard}.
She also exhibited a uniformly elliptic two-point conductance
law for which this coefficient is positive
\cite[arXiv v2, proof of Theorem~27]{Couillard}.

In a related class of models \cite[Section~1.1]{CS}, a walker
jumping from $x$ at time $t$ chooses direction $u\in\U$ with
probability
\[
 \frac{\omega_t(\{x,x+u\})e^{\lambda\ell\cdot u}}
 {\sum_{w\in\U}\omega_t(\{x,x+w\})e^{\lambda\ell\cdot w}},
\]
where $\omega_t(e)$ denotes the conductance of edge $e$ and the
denominator is assumed to be positive.
For static i.i.d.\ uniformly elliptic conductances, Berger,
Gantert and Nagel \cite[Fact~2 and Section~2]{BGN2019}
used a coupling argument to show that the projected speed
is eventually strictly increasing in $\lambda$ for $\ell=e_1$.
Couillard and Scali adapt this argument to uniformly elliptic
dynamical conductances. Proposition~7 of \cite{CS} states that
the projected speed is eventually nondecreasing in $\lambda$
for every fixed bias direction $\ell$.

For the walk on the infinite cluster of static Bernoulli bond
percolation with $p_c(d)<p<1$, Fribergh and Hammond \cite{FH2014}
identified a critical bias $\lambda_c(p,\ell,d)$ above which
the velocity vanishes.
In our model, attempt directions are sampled independently of
the environment, and an attempt across a closed edge leaves
the walker at its current site. By Remark~\ref{rem:limiting-speed},
\[
 \lim_{\lambda\to\infty}v_\ell(\lambda)>0
 \qquad\text{for every }\mu>0\text{ and }\|\ell\|_2=1.
\]

Avena, Blondel and Faggionato \cite[Theorem~1(iv)]{ABF2018}
derived a convergent series for the asymptotic velocity by
perturbing the generator of the environment seen from the walker.
They assume that the $L^2$ operator norm of the perturbation
is smaller than the spectral gap of the underlying environment
\cite[Assumptions~2 and~6]{ABF2018}.

Here we derive the Taylor expansion of $V(q(z))$ at $z=0$
from the regeneration formula \eqref{eq:regen-velocity}.
To obtain the explicit bound on the stopping stage in
Appendix~\ref{sec:cutoff}, we use Stadje's convolution formula
for the tail of the $M/G/\infty$ busy period \cite{Stadje1985},
as given by Abate and Whitt \cite[p.~400, Eqs.~(5.2)--(5.4)]{AW1999}.

\section{Regeneration and analyticity}\label{sec:regeneration}

\begin{definition}\label{def:live-copy-construction}
Fix an attempt law $q$ on $\U$.
Let $0<t_1<t_2<\cdots$ be the arrival times of a rate-one
Poisson process. Independently of this process, let
$(U_i,L_i,\xi_i)_{i\ge1}$ be i.i.d.\ with common law
\[
 q\otimes\operatorname{Exp}(\mu)
 \otimes\operatorname{Bernoulli}(p).
\]
We also use $\Prob_q$ and $\E_q$ for probability and expectation
on this marked space when working with the copy construction.
The $i$th attempt at time $t_i$ creates copy $i$, which is
alive on $[t_i,t_i+L_i)$.

For $e\in E(\Z^d)$, write $R_t(e)=?$ if $e$ is unrecorded
and $R_t(e)=(b,j)$ if the recorded state of $e$ is
$b\in\{0,1\}$ and its carrier is the live copy $j$.
Initially,
\[
 X_0=0,\qquad R_0(e)=?\quad(e\in E(\Z^d)).
\]
At attempt $i$, query $\mathfrak{e}_i=\{X_{t_i-},X_{t_i-}+U_i\}$ and set
\[
\begin{aligned}
 R_{t_i}(\mathfrak{e}_i)
 &=(B_i,J_i)
 =\begin{cases}
   (\xi_i,i), & R_{t_i-}(\mathfrak{e}_i)=?,\\
   R_{t_i-}(\mathfrak{e}_i), & R_{t_i-}(\mathfrak{e}_i)\ne ?,
  \end{cases}\\
 X_{t_i}-X_{t_i-}&=B_iU_i.
\end{aligned}
\]
All other records remain unchanged.
If $J_i\ne i$, copy $i$ is auxiliary and carries no record.

Between attempts, $X$ is constant and records change only
at the expiration times $s_j=t_j+L_j$, according to
\[
 R_{s_j}(e)=
 \begin{cases}
  ?, & R_{s_j-}(e)\in\{0,1\}\times\{j\},\\
  R_{s_j-}(e), & \text{otherwise},
 \end{cases}
 \qquad e\in E(\Z^d).
\]

Define the number of live copies, including auxiliary copies,
and the set of regeneration times by
\[
 C_t=\sum_{i\ge1}\one_{\{t_i\le t<s_i\}},\qquad
 \mathcal R=\{t>0:C_{t-}>0,\ C_t=0\}.
\]
The first regeneration time and the number of attempts in
the first cycle are
\[
 \tau=\inf\mathcal R=\inf\{t>t_1:C_t=0\},\qquad
 N=\sum_{i\ge1}\one_{\{t_i\le\tau\}}.
\]
The pair $(\mathcal R,N)$ is determined by $(t_i,L_i)_{i\ge1}$
and is therefore independent of $(U_i,\xi_i)_{i\ge1}$.
Walks with different attempt laws and the finite-window walks
of Section~\ref{sec:window} share the same regeneration times
when constructed from the same sequence $(t_i,L_i)_{i\ge1}$.
\end{definition}

\begin{lemma}\label{lem:copy-walk-law}
Let $X$ be the original walk and $X^{\rm copy}$ the walk
constructed in Definition~\ref{def:live-copy-construction},
both with attempt law $q$. If $X_0=0$ and
$\eta_0\sim\operatorname{Bernoulli}(p)^{\otimes E(\Z^d)}$, then
\[
 (X_t)_{t\ge0}\overset{\mathrm d}{=}
 (X_t^{\rm copy})_{t\ge0}.
\]
\end{lemma}

\begin{proof}
Construct $X^{\rm copy}$ recursively using the attempt times
and directions $(t_i,U_i)_{i\ge1}$ of $X$.
Let $(L_i',\xi_i')_{i\ge1}$ be i.i.d.\ with law
$\operatorname{Exp}(\mu)\otimes\operatorname{Bernoulli}(p)$,
independently of all inputs of $X$.
At attempt $i$, let $\mathfrak{e}_i$ be the edge queried by $X^{\rm copy}$
and $H_i$ the waiting time from $t_i$ to the next refresh of
$\mathfrak{e}_i$ in the original environment. Set
\[
 (L_i,\xi_i)=
 \begin{cases}
  (H_i,\eta_{t_i-}(\mathfrak{e}_i)), & R_{t_i-}(\mathfrak{e}_i)=?,\\
  (L_i',\xi_i'), & R_{t_i-}(\mathfrak{e}_i)\ne ?.
 \end{cases}
\]
Both $\mathfrak{e}_i$ and $R_{t_i-}$ are measurable with respect to
\[
 \mathcal G_i
 =\sigma\bigl((t_j,U_j)_{j\ge1},(L_j,\xi_j)_{j<i}\bigr).
\]
Fix an edge $e$ and set
$A_{i,e}=\{\mathfrak{e}_i=e,\ R_{t_i-}(e)=?\}$.
Condition on all attempt times and directions, the pairs
$(L_j',\xi_j')_{j<i}$, all clocks and marks on other edges, and the refresh
times of $e$ before $t_i$ with all its past and initial marks
except the one determining $\eta_{t_i-}(e)$.
For every $G\in\mathcal G_i$, these data determine $G\cap A_{i,e}$.
Indeed, replay the earlier attempts until the first query of $e$
in the refresh interval containing $t_i$ (starting at zero if
there was no refresh). Such a query rules out $A_{i,e}$, since
the record would still be present. If there is no such query,
all earlier pairs can be recovered from the revealed data.
The omitted mark and the waiting time to the next refresh of $e$
are conditionally independent, with laws $\operatorname{Bernoulli}(p)$
and $\operatorname{Exp}(\mu)$, respectively. Summing over $e$
and using the independent auxiliary pair on a recorded query gives
\[
 \mathcal L\bigl((L_i,\xi_i)\mid\mathcal G_i\bigr)
 =\operatorname{Exp}(\mu)\otimes\operatorname{Bernoulli}(p).
\]

Thus $(t_i,U_i,L_i,\xi_i)_{i\ge1}$ has the joint law specified
in Definition~\ref{def:live-copy-construction}.

Fix $i\ge1$ and put $j=J_i$. Since copy $j$ carries the record
of $\mathfrak{e}_i$, we have $\mathfrak{e}_j=\mathfrak{e}_i$ and $t_j\le t_i<s_j$.
Moreover, $s_j$ is the first refresh time of $\mathfrak{e}_j$ after $t_j$.
Hence
\[
 B_i=\xi_j=\eta_{t_j-}(\mathfrak{e}_j)=\eta_{t_i-}(\mathfrak{e}_i).
\]
Thus $X^{\rm copy}$ satisfies the same update rule as $X$
at every attempt. Since both walks start at the origin and
are constant between attempts, induction gives, almost surely,
\[
 X_t=\sum_{i:\,t_i\le t}B_iU_i=X_t^{\rm copy},
 \qquad t\ge0.
\]
\end{proof}

\begin{proposition}\label{prop:copy-regeneration-speed}
In Definition~\ref{def:live-copy-construction}, set $\tau_0=0$
and let $\tau_1=\tau<\tau_2<\cdots$ be the successive
regeneration times. The cycles
\[
 \left(
  \tau_j-\tau_{j-1},
  (t_i-\tau_{j-1},U_i,L_i,\xi_i)_{\tau_{j-1}<t_i\le\tau_j}
 \right),
 \qquad j\ge1,
\]
are i.i.d. Moreover, $(\tau,N)$ is independent of
$(U_i,\xi_i)_{i\ge1}$, and
\[
 T_{\rm r}:=\E[\tau]=e^{1/\mu},\qquad
 \E[e^{bN}]<\infty\quad\text{for some }b>0.
\]
For every attempt law $q$, the walk has deterministic velocity
\begin{equation}\label{eq:regen-velocity}
 V(q)=\lim_{t\to\infty}\frac{X_t}{t}
     =\frac{\E_q[X_\tau]}{T_{\rm r}}
 \qquad\text{a.s.}
\end{equation}
\end{proposition}

\begin{proof}
By Lemma~\ref{lem:copy-walk-law}, we may work with the copy
construction. Let
\[
 \mathcal H_t
 =\sigma\bigl(
   \one_{\{t_i\le r\}},\one_{\{s_i\le r\}}:
   i\ge1,\ 0\le r\le t
 \bigr).
\]
On $\{C_t=j\}$ with $j\ge1$, let $i_1<\cdots<i_j$ be the
indices of the live copies. Their ages and residual lifetimes
are
\[
 a_k=t-t_{i_k},\qquad
 Z_k=L_{i_k}-a_k=s_{i_k}-t,\qquad 1\le k\le j.
\]
The indices $i_k$ and ages $a_k$ are $\mathcal H_t$-measurable.
Given the arrival times up to $t$, $\mathcal H_t$ reveals the
lifetimes of the expired copies and only the inequalities
$L_{i_k}>a_k$ for the live copies.

Since the lifetimes are i.i.d.\ $\operatorname{Exp}(\mu)$
and independent of the arrival process, the memoryless property
gives, on $\{C_t=j\}$,
\[
\begin{aligned}
 \mathcal L\bigl((Z_1,\ldots,Z_j)\mid\mathcal H_t\bigr)
 &=\operatorname{Exp}(\mu)^{\otimes j},\\
 \mathcal L\!\left(
   \min_{1\le k\le j}Z_k\,\middle|\,\mathcal H_t
 \right)
 &=\operatorname{Exp}(j\mu).
\end{aligned}
\]
Conditional on $\mathcal H_t$, the waiting time to the next
attempt has law $\operatorname{Exp}(1)$ and is independent
of the residual lifetimes. Thus $(C_t)_{t\ge0}$ is a
birth--death chain with transition rates
\[
 j\xrightarrow{1}j+1\quad(j\ge0),\qquad
 j\xrightarrow{j\mu}j-1\quad(j\ge1).
\]
Here $\tau$ is the first return time of $C$ to $0$ after
leaving $0$, and $N$ counts its upward jumps in $(0,\tau]$.
Since $C$ is determined by $(t_i,L_i)_{i\ge1}$, the pair
$(\tau,N)$ is independent of $(U_i,\xi_i)_{i\ge1}$ and its
law depends only on $\mu$.

By \cite[Lemma~3.5]{HS2020} for $0<\mu\le1$ and
\cite[Lemma~2.2]{AGSS2024} for $\mu>1$,
\[
 T_{\rm r}=\E[\tau]=e^{1/\mu}.
\]
Moreover, \cite[Lemma~2.3]{AGSS2024} gives, for some $c_\mu>0$,
\[
 \Prob(N\ge m)\le e^{-c_\mu m}\quad(m\ge2),
\]
so $\E[e^{bN}]<\infty$ for every $0<b<c_\mu$.

Write $M_i=(U_i,L_i,\xi_i)$ and let $(\mathcal F_t)_{t\ge0}$
be the natural filtration of the marked Poisson process
$(t_i,M_i)_{i\ge1}$, with $M_i$ revealed at time $t_i$.
Set $N_t=\sum_{i\ge1}\one_{\{t_i\le t\}}$ and adopt the
convention $\tau_j=\infty$ if $|\mathcal R|<j$.
For every $j\ge1$ and $t\ge0$,
\[
 \{\tau_j\le t\}
 =\{|\mathcal R\cap(0,t]|\ge j\}
 \in\mathcal H_t\subseteq\mathcal F_t.
\]
Suppose that $\tau_j<\infty$ almost surely for some $j\ge0$.
By the strong Markov property of the marked Poisson process,
\[
 \mathcal L\bigl(
   (t_{N_{\tau_j}+i}-\tau_j,M_{N_{\tau_j}+i})_{i\ge1}
   \mid\mathcal F_{\tau_j}\bigr)
 =\mathcal L\bigl((t_i,M_i)_{i\ge1}\bigr).
\]
Since $C_{\tau_j}=0$, the $(j+1)$st marked cycle is independent
of $\mathcal F_{\tau_j}$ and has the same law as the first.
In particular,
\[
 \mathcal L(\tau_{j+1}-\tau_j\mid\mathcal F_{\tau_j})
 =\mathcal L(\tau).
\]
Since $\tau_0=0$ and $\E[\tau]<\infty$, induction shows that
all $\tau_j$ are finite almost surely and that the marked
cycles are i.i.d.

For $j\ge1$, put $T_j=\tau_j-\tau_{j-1}$ and define
\[
 \Gamma_j=
 \left(
 T_j,
 \left(
 X_{\tau_{j-1}+(s\wedge T_j)}-X_{\tau_{j-1}},
 C_{\tau_{j-1}+(s\wedge T_j)}
 \right)_{s\ge0}
 \right).
\]
Since all edge records are empty at the start of each cycle,
spatial translation invariance implies that each $\Gamma_j$
is the same measurable function of its marked cycle.
Hence the $\Gamma_j$ are i.i.d.
Since $B_i\in\{0,1\}$, $\|U_i\|_1=1$ and $N$ has an
exponential moment,
\[
 \E_q\!\left[\sup_{0\le s\le\tau}\|X_s\|_1\right]
 \le \E_q\!\left[\sum_{i=1}^N B_i\right]
 \le \E[N]<\infty.
\]
For $j\ge1$, set
\[
 D_j=X_{\tau_j}-X_{\tau_{j-1}},\qquad
 D_j^*=\sup_{\tau_{j-1}\le s\le\tau_j}
       \|X_s-X_{\tau_{j-1}}\|_1.
\]
The triples $(T_j,D_j,D_j^*)$, $j\ge1$, are i.i.d., with
\[
 \E[T_1]=T_{\rm r}<\infty,\qquad
 \E_q[\|D_1\|_1]\le\E_q[D_1^*]<\infty.
\]
As in the proof of \cite[Proposition~3.1]{AGSS2024},
the strong law of large numbers gives
\[
 \frac1n(\tau_n,X_{\tau_n})
 =\frac1n\sum_{j=1}^n(T_j,D_j)
 \xrightarrow[n\to\infty]{\mathrm{a.s.}}
 (T_{\rm r},\E_q[X_\tau]).
\]
Let $K(t)=\max\{j\ge0:\tau_j\le t\}$.
Since $\tau_n/n\to T_{\rm r}>0$ almost surely and
$\tau_{K(t)}\le t<\tau_{K(t)+1}$,
\[
 K(t)\longrightarrow\infty,\qquad
 \frac{K(t)}{t}\longrightarrow\frac1{T_{\rm r}}
 \qquad\text{a.s.}
\]
For every $\varepsilon>0$,
\[
 \sum_{j\ge1}\Prob_q(D_j^*>\varepsilon j)
 =\sum_{j\ge1}\Prob_q(D_1^*>\varepsilon j)
 \le\frac{\E_q[D_1^*]}{\varepsilon}<\infty.
\]
By the Borel--Cantelli lemma, $D_j^*/j\to0$ almost surely.
Consequently, almost surely,
\[
\begin{aligned}
 \frac{\|X_t-X_{\tau_{K(t)}}\|_1}{t}
 &\le\frac{D_{K(t)+1}^*}{K(t)+1}
      \frac{K(t)+1}{t}
 \xrightarrow[t\to\infty]{}0,\\
 \frac{X_t}{t}
 &=\frac{X_{\tau_{K(t)}}}{K(t)}
   \frac{K(t)}{t}
   +\frac{X_t-X_{\tau_{K(t)}}}{t}
 \xrightarrow[t\to\infty]{}
 \frac{\E_q[X_\tau]}{T_{\rm r}}.
\end{aligned}
\]
\end{proof}
\begin{lemma}\label{lem:analytic}
Fix $p\in(0,1)$ and $\mu>0$. For some $\epsilon>0$, $V$
extends holomorphically to
\[
 D_\epsilon
 =\left\{q\in\mathbb C^{\U}:
   \sum_{u\in\U}|q_u|<1+\epsilon\right\}.
\]
In particular, $\Delta_{\U}\subset D_\epsilon$, where
\[
 \Delta_{\U}
 =\left\{q\in[0,\infty)^{\U}:
   \sum_{u\in\U}q_u=1\right\}
\]
is the closed simplex of attempt laws.
\end{lemma}

\begin{proof}
For $\mathbf u=(u_1,\ldots,u_m)\in\U^m$, let $X(\mathbf u)$
denote the displacement after $m$ attempts in the construction of
Definition~\ref{def:live-copy-construction}, with the first $m$
attempt directions prescribed by $\mathbf u$.
Then $\|X(\mathbf u)\|_1\le m$. For $q\in\Delta_{\U}$, the direction marks satisfy
\[
 U_j\overset{\mathrm{i.i.d.}}{\sim}q,\qquad
 (U_j)_{j\ge1}\perp\!\!\!\perp(N,X(\mathbf u))
\]
for each fixed direction sequence $\mathbf u$. Decomposing the numerator in
\eqref{eq:regen-velocity} according to $N$ and the first $N$ marks gives
\begin{equation}\label{eq:word-series}
 V(q)=\frac{\E_q[X_\tau]}{T_{\rm r}}
 =\frac1{T_{\rm r}}\sum_{m\ge1}\sum_{\mathbf u\in\U^m}
   \E\!\left[X(\mathbf u)\one_{\{N=m\}}\right]\prod_{i=1}^m q_{u_i}.
\end{equation}
Choose $b>0$ as in Proposition~\ref{prop:copy-regeneration-speed}.
For $m\ge1$ and $q\in\mathbb C^{\U}$ with $\|q\|_1\le e^{b/2}$,
\[
\begin{aligned}
 \sum_{\mathbf u\in\U^m}
 \bigl\|\E[X(\mathbf u)\one_{\{N=m\}}]\bigr\|_1
 \prod_{i=1}^m|q_{u_i}|
 &\le m\Prob(N=m)\|q\|_1^m\\
 &\le m e^{bm/2}\Prob(N=m).
\end{aligned}
\]
Since
\[
 \sum_{m\ge1}m e^{bm/2}\Prob(N=m)
 =\E[Ne^{bN/2}]
 \le\frac{2}{b}\E[e^{bN}]<\infty,
\]
the series in \eqref{eq:word-series} converges absolutely and
uniformly on $\{q\in\mathbb C^{\U}:\|q\|_1\le e^{b/2}\}$.
Set $\epsilon=e^{b/2}-1>0$. The sum is holomorphic on $D_\epsilon$
and agrees with $V$ on $\Delta_{\U}$ by \eqref{eq:word-series}.
\end{proof}

\section{Exact computation of the Taylor polynomials}\label{sec:window}
\begin{definition}\label{def:finite-window}
Fix an integer $n\ge1$ and put $R=n+1$. In coordinates centered at the walker, set
\[
 B_R=\{x\in\Z^d:\|x\|_1\le R\},\qquad
 E_R=\bigl\{\{x,y\}:x,y\in B_R,\ \|x-y\|_1=1\bigr\}.
\]
A window state is a configuration $s\in\{?,0,1\}^{E_R}$, where
for each $e\in E_R$,
\[
 s(e)=
 \begin{cases}
  ? & \text{if the state of $e$ is unrecorded},\\
  0 & \text{if $e$ is recorded as closed},\\
  1 & \text{if $e$ is recorded as open}.
 \end{cases}
\] 
The erasure transitions are
\[
 s(e)\xrightarrow{\mu}?,
 \qquad e\in E_R,\quad s(e)\in\{0,1\},
\]
with all other entries unchanged. The erasure clocks and
the attempt clock are mutually independent. For each $u\in\U$, attempts in direction $u$ occur at rate $q_u(z)$.
At each such attempt, query the edge $e=\{0,u\}$ using a fresh
mark $\xi\sim\operatorname{Bernoulli}(p)$. The resulting configuration
$\widetilde s$ is given by
\[
 \widetilde s(f)=
 \begin{cases}
  \xi & \text{if } f=e \text{ and } s(e)=?,\\
  s(f) & \text{otherwise},
 \end{cases}
 \qquad f\in E_R.
\] 
The displacement $\Delta Y$ and the recentered state $s'$ are
given by
\[
 \Delta Y=\widetilde s(e)u,\qquad
 s'(f)=
 \begin{cases}
  \widetilde s(f+\Delta Y), & f+\Delta Y\in E_R,\\
  ?, & f+\Delta Y\notin E_R,
 \end{cases}
 \qquad f\in E_R,
\]
where $f+v=\{x+v:x\in f\}$. 
\end{definition}

\begin{proposition}\label{prop:window-stationary-velocity}
For real nonnegative $z$, let $(S_t)_{t\ge0}$ be the window process
and $Y_t$ the cumulative displacement up to time $t$.
Write $Q_n$ for the row generator of $(S_t)_{t\ge0}$ and
$\one$ for the column vector of ones. The window process has a unique stationary distribution
$\pi_n=\pi_n(z)$, written as a column vector.
With $D(z)$ as in \eqref{eq:normalized}, we have
\begin{equation}\label{eq:stationary-system}
 M(z)\pi_n=\one,\qquad
 M(z)=D(z)Q_n^{\mathsf T}+\one\one^{\mathsf T},\qquad
 \det M(z)\ne0.
\end{equation} 
The instantaneous drift of $Y$ in state $s$ is
\begin{equation}\label{eq:finite-drift}
 J(s)=\lim_{h\downarrow0}\frac{\E_s[Y_h-Y_0]}{h}
 =\sum_{u\in\U}q_u(z)u
   \bigl(\one_{\{s(\{0,u\})=1\}}+p\one_{\{s(\{0,u\})=?\}}\bigr).
\end{equation}
Let $s_?$ denote the configuration with $s_?(e)=?$ for all $e\in E_R$.
For every initial window state $s_0$,
\[
 \lim_{t\to\infty}\frac{Y_t}{t}
 =W_n(z)
 =\sum_s\pi_n(s)J(s)
 =\frac{\E_{s_?}[Y_\tau]}{T_{\rm r}}
 \qquad \Prob_{s_0}\text{-a.s.}
\]
Here $\tau$ in the expectation from $s_?$ is the common
regeneration time of the infinite-volume and finite-window walks
started with empty records and coupled as in Section~\ref{sec:regeneration}.
\end{proposition}

\begin{proof}
By independence of the attempt and erasure clocks,
\[
 \inf_s\Prob_s(S_1=s_?)
 \ge e^{-1}(1-e^{-\mu})^{|E_R|}>0.
\]
Thus every closed communicating class contains $s_?$.
Since the state space is finite, there is a unique closed
communicating class and hence a unique stationary distribution
$\pi_n$, with
\[
 \ker Q_n^{\mathsf T}=\operatorname{span}\{\pi_n\}.
\]
Stationarity and normalization give $M(z)\pi_n=\one$.
Since $Q_n\one=0$ and $D(z)>0$,
\[
\begin{aligned}
 \one^{\mathsf T}M(z)
 &=(\one^{\mathsf T}\one)\one^{\mathsf T},\\
 \ker M(z)
 &=\ker Q_n^{\mathsf T}\cap\ker(\one^{\mathsf T})\\
 &=\operatorname{span}\{\pi_n\}\cap\ker(\one^{\mathsf T})\\
 &=\{0\}.
\end{aligned}
\]
So $\det M(z)\ne0$, proving \eqref{eq:stationary-system}.
Weighting the mean displacement per attempt in direction $u$
by $q_u(z)$ and summing over $u\in\U$ gives
\eqref{eq:finite-drift}. This includes moves with
$\Delta Y\ne0$ and $s'=s$.

Suppose $S_0=s_?$. In the common live-copy construction,
each record corresponds to a live copy, and discarding a record
leaves the lifetime of the corresponding copy unchanged.
For the window dynamics, use the history $\mathcal H_t$ from
Proposition~\ref{prop:copy-regeneration-speed} augmented by
$(U_i,\xi_i)$ for $t_i\le t$. It determines the retained carriers
without revealing their expiration times in advance. Their residual
lifetimes are therefore independent $\operatorname{Exp}(\mu)$
variables conditional on this history, and future attempts are
independent of them. This realizes Definition~\ref{def:finite-window}.
Thus $S_\tau=s_?$ and the finite-window walk regenerates at
the same time $\tau$ as the infinite-volume walk in
Proposition~\ref{prop:copy-regeneration-speed}. Moreover,
\[
 \sup_{0\le t\le\tau}\|Y_t-Y_0\|_1\le N.
\] 
For an arbitrary initial state $s_0$, let
$H=\inf\{t\ge0:S_t=s_?\}$.
Iterating the uniform lower bound on $\Prob_s(S_1=s_?)$
gives $\Prob_{s_0}(H<\infty)=1$.
By the strong Markov property at $H$ and the regenerative
strong law,
\[
 \lim_{t\to\infty}\frac{Y_t}{t}
 =\lim_{t\to\infty}\frac{Y_{H+t}-Y_H}{t}
 =\frac{\E_{s_?}[Y_\tau]}{T_{\rm r}}
 \qquad \Prob_{s_0}\text{-a.s.}
\]
Let $N_t$ denote the number of attempts by time $t$.
Since $N_t\sim\operatorname{Poisson}(t)$ and $\|Y_t\|_1\le N_t$,
\[
 \E_{s_0}\!\left[\left\|\frac{Y_t}{t}\right\|_1^2\right]
 \le\frac{\E[N_t^2]}{t^2}
 =1+\frac1t\le2,\qquad t\ge1.
\]
Thus $(Y_t/t)_{t\ge1}$ is uniformly integrable, and the
convergence also holds in $L^1$.
Integrating the drift in \eqref{eq:finite-drift} and using
stationarity under $\Prob_{\pi_n}$ gives
\[
\begin{aligned}
 \frac{\E_{s_?}[Y_\tau]}{T_{\rm r}}
 &=\lim_{t\to\infty}\frac{\E_{\pi_n}[Y_t]}{t}\\
 &=\lim_{t\to\infty}\frac1t
   \int_0^t\E_{\pi_n}[J(S_v)]\,dv\\
 &=\sum_s\pi_n(s)J(s).
\end{aligned}
\]
\end{proof}

\begin{proposition}\label{prop:window-taylor-recursion}
The components of $\pi_n(z)$ and $W_n(z)$ are rational functions
of $(p,\mu,z)$. For each fixed $(p,\mu)\in(0,1)\times(0,\infty)$,
both functions extend holomorphically to a neighborhood of $z=0$. Write
\[
 M(z)=M_0+\sum_{u\notin A}z_uM_u,\qquad M_0=M(0).
\]
Let $e_u$ denote the unit multi-index corresponding to $z_u$.
The Taylor coefficients $\pi_\nu=[z^\nu]\pi_n(z)$ satisfy
\begin{equation}\label{eq:stationary-recursion}
 \pi_0=M_0^{-1}\one,\qquad
 \pi_\nu=-M_0^{-1}
 \sum_{\substack{u\notin A\\\nu_u>0}}M_u\pi_{\nu-e_u}
 \quad (|\nu|>0).
\end{equation}
The recursion determines the coefficients $\pi_\nu$ in order
of increasing total degree $|\nu|$. The Taylor coefficients
of $W_n$ are then given by
\[
 [z^\nu]W_n(z)
 =\sum_s\sum_{\alpha+\beta=\nu}
   \pi_\alpha(s)\,[z^\beta]J(s),
\]
where $J$ is given by \eqref{eq:finite-drift}.
\end{proposition}

\begin{proof}
By \eqref{eq:normalized}, the erasure and attempt rates,
respectively, after multiplication by $D(z)$ are
\[
 \mu D(z)=\mu\Bigl(|A|+\sum_{v\notin A}z_v\Bigr),
 \qquad
 D(z)q_u(z)=
 \begin{cases}
  1, & u\in A,\\
  z_u, & u\notin A.
 \end{cases}
\]
For an unrecorded edge, the open and closed outcomes have
probabilities $p$ and $1-p$, respectively. Hence
\[
 M(z)=D(z)Q_n^{\mathsf T}+\one\one^{\mathsf T}
 =M_0+\sum_{u\notin A}z_uM_u,
\]
where the entries of $M_0$ and each $M_u$ are polynomials
in $(p,\mu)$. By \eqref{eq:finite-drift}, $D(z)J(s)$ is polynomial in $(p,z)$
for each $s$. By Cramer's rule applied to
\eqref{eq:stationary-system}, $\det M(z)\,\pi_n(z)$ is polynomial
in $(p,\mu,z)$. Hence so is
\[
 D(z)\det M(z)\,W_n(z)
 =\sum_s \bigl(\det M(z)\,\pi_n(s)\bigr)
          \bigl(D(z)J(s)\bigr).
\]
This proves rationality. Since
$D(0)\det M(0)=k\det M_0\ne0$,
both functions extend holomorphically to a neighborhood of $z=0$.

Extracting the coefficient of $z^\nu$ from
\eqref{eq:stationary-system} gives
\[
 \one_{\{\nu=0\}}\one
 =[z^\nu]\bigl(M(z)\pi_n(z)\bigr)
 =M_0\pi_\nu+
   \sum_{\substack{u\notin A\\\nu_u>0}}M_u\pi_{\nu-e_u}.
\]
Solving for $\pi_\nu$ gives \eqref{eq:stationary-recursion}.
Since $|\nu-e_u|=|\nu|-1$ whenever $\nu_u>0$, the recursion
proceeds in order of increasing total degree.
The expression for $[z^\nu]W_n(z)$ follows from the Cauchy
product formula applied to $W_n(z)=\sum_s\pi_n(s)J(s)$.
\end{proof}

\begin{proposition}\label{prop:jets}
For every $\nu\in\mathbb N_0^{\U\setminus A}$ with $|\nu|\le n$,
\[
 [z^\nu]W_n(z)=[z^\nu]V(q(z)).
\]
\end{proposition}

\begin{proof}
For $z\ge0$, start $X$ and $Y$ at the origin with empty records
and couple them using the same marked Poisson process
$(t_i,U_i,L_i,\xi_i)_{i\ge1}$, with $U_i\sim q(z)$.
Since discarding a window record leaves its carrier's lifetime
unchanged, both walks have the same first regeneration time $\tau$. Set
\[
 K=\sum_{i=1}^N\one_{\{U_i\notin A\}}.
\]
Suppose that $X$ queries the same edge $e$ at attempts
$i<j\le N$ and that $e\not\subseteq X_{t_r}+B_R$ for some
$i\le r<j$. Put
\[
 x=X_{t_i-},\qquad y=X_{t_r},\qquad x'=X_{t_j-}.
\]
Since $x,x'\in e$ and $R=n+1$, there exists $v\in e$ such that
\[
 \|v-y\|_1\ge n+2,\qquad
 \max\{\|v-x\|_1,\|v-x'\|_1\}\le1.
\] 

Figure~\ref{fig:window-exit} illustrates this geometry for $R=2$.

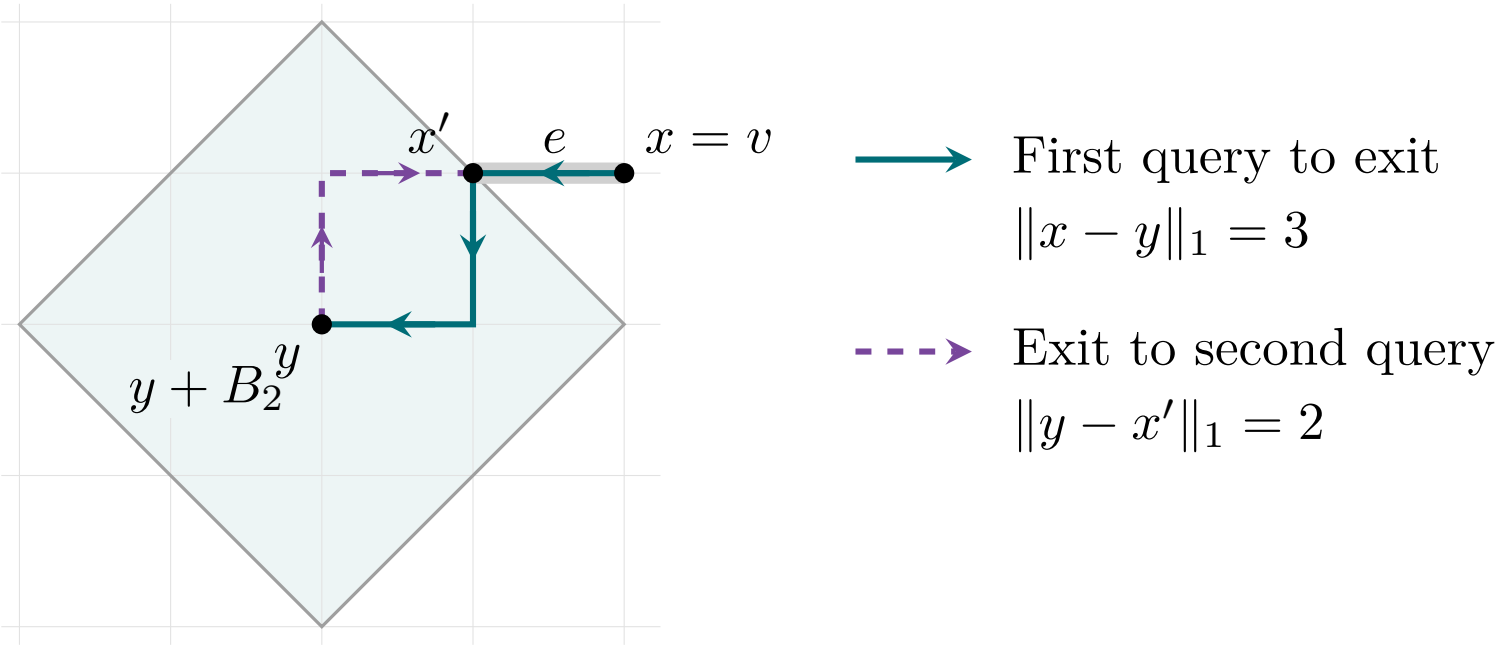
\begin{figure}[htbp]
\centering
\definecolor{windowteal}{HTML}{006D77}
\definecolor{windowpurple}{HTML}{78469B}
\begin{tikzpicture}[
  x=1cm,y=1cm,font=\small,>=stealth,
  outward/.style={draw=windowteal,line width=1.15pt},
  back/.style={draw=windowpurple,line width=1.15pt,dashed}
]
  \coordinate (Y) at (0,0);
  \coordinate (X) at (2,1);
  \coordinate (Q) at (1,1);

  \fill[windowteal!7]
    (2,0)--(0,2)--(-2,0)--(0,-2)--cycle;

  \foreach \k in {-2,-1,0,1,2}{
    \draw[gray!23,very thin] (\k,-2.12)--(\k,2.12);
    \draw[gray!23,very thin] (-2.12,\k)--(2.24,\k);
  }

  \draw[gray!75,line width=.6pt]
    (2,0)--(0,2)--(-2,0)--(0,-2)--cycle;

  \node[fill=windowteal!7,inner sep=1pt]
    at (-.76,-.43) {$y+B_2$};

  \draw[gray!37,line width=4pt] (X)--(Q);
  \draw[outward] (X)--(Q)--(1,0)--(Y);
  \draw[outward,->] (1.77,1)--(1.43,1);
  \draw[outward,->] (1,.75)--(1,.42);
  \draw[outward,->] (.75,0)--(.42,0);

  \draw[back] (Y)--(0,1)--(Q);
  \draw[draw=windowpurple,->,thick] (0,.34)--(0,.65);
  \draw[draw=windowpurple,->,thick] (.34,1)--(.65,1);

  \foreach \P in {X,Q,Y}
    \fill (\P) circle[radius=1.9pt];

  \node[below left]  at (Y) {$y$};
  \node[above left]  at (Q) {$x'$};
  \node[above right] at (X) {$x=v$};
  \node[above] at (1.54,1) {$e$};

  \draw[outward,->] (3.53,1.09)--(4.30,1.09);
  \node[anchor=west] at (4.43,1.09)
    {First query to exit};
  \node[anchor=west] at (4.43,.60)
    {$\|x-y\|_1=3$};

  \draw[back,->] (3.53,-.18)--(4.30,-.18);
  \node[anchor=west] at (4.43,-.18)
    {Exit to second query};
  \node[anchor=west] at (4.43,-.67)
    {$\|y-x'\|_1=2$};

\end{tikzpicture}
\caption{Two queries of the same edge $e=\{x,x'\}$ for $R=2$.
The walker crosses $e$ from $x$ to $x'$ and continues to $y$
along the solid path. The diamond represents the window $y+B_2$,
with $v=x$ outside and $x'$ on its boundary. The walker returns
to $x'$ along the dashed path and queries $e$ again}
\label{fig:window-exit}
\end{figure}

Let $L=\sum_{h=i}^{j-1}B_h$ be the number of successful
attempts from $i$ through $j-1$. Since
\[
 aL-\ell\cdot(x'-x)
 =\sum_{\substack{i\le h<j\\U_h\notin A}}
   B_h\delta_{U_h}
 \le 2aK
\]
and $x'-x\in\U\cup\{0\}$, we obtain
\[
 2(n+1)
 \le\|x-y\|_1+\|y-x'\|_1
 \le L
 \le 2K+\frac{\ell\cdot(x'-x)}{a}
 \le 2K+1.
\]
Such an exit requires $K\ge n+1$. Thus, on $\{K\le n\}$,
\[
 \mathfrak{e}_i=\mathfrak{e}_j
 \quad\Longrightarrow\quad
 \mathfrak{e}_i\subseteq\bigcap_{r=i}^{j-1}(X_{t_r}+B_R),
 \qquad 1\le i<j\le N.
\]
On this event, suppose the positions and the bit--carrier
pairs read at all earlier attempts have agreed. Both walks query
$\mathfrak{e}_i$ at $t_i$. If it was queried before, it stayed
in the window since its last query, so the common carrier either
survived in both walks or expired in both. For a first query or
after expiration both use $(\xi_i,i)$. Thus the pairs and the
positions again agree. Induction gives
\[
 \{K\le n\}
 \subseteq
 \{X_t=Y_t\text{ for all }0\le t\le\tau\}.
\]

Put
\[
 s=\sum_{u\notin A}q_u(z)
  =\frac{\|z\|_1}{k+\|z\|_1},
 \qquad
 \Delta(z)=V(q(z))-W_n(z).
\]
By independence of $N$ and the i.i.d.\ directions
$(U_i)_{i\ge1}$, we have $K\mid N\sim\operatorname{Bin}(N,s)$. By the coupling,
\[
 \|X_\tau-Y_\tau\|_1
 \le 2N\one_{\{K>n\}}.
\]
The conditional binomial law gives
\[
 \E\!\left[\binom{K}{n+1}\,\middle|\,N\right]
 =\binom{N}{n+1}s^{n+1}.
\]
Thus \eqref{eq:regen-velocity} and
Proposition~\ref{prop:window-stationary-velocity} give
\begin{equation}\label{eq:window-error}
\begin{aligned}
 \|\Delta(z)\|_1
 &=\frac{\|\E[X_\tau-Y_\tau]\|_1}{T_{\rm r}}\\
 &\le\frac{2}{T_{\rm r}}\E[N\one_{\{K>n\}}]\\
 &\le\frac{2}{T_{\rm r}}
   \E\!\left[N\binom{K}{n+1}\right]\\
 &=\frac{2s^{n+1}}{T_{\rm r}}
   \E\!\left[N\binom{N}{n+1}\right].
\end{aligned}
\end{equation}
By Proposition~\ref{prop:copy-regeneration-speed},
$\E[N\binom{N}{n+1}]<\infty$. Since $s\le\|z\|_1/k$,
\[
 \|\Delta(z)\|_1=O(\|z\|_1^{n+1})
 \qquad(z\to0,\ z\ge0).
\]

By Lemma~\ref{lem:analytic} and
Proposition~\ref{prop:window-taylor-recursion},
$\Delta$ extends holomorphically to a neighborhood of $0$.
For each fixed $w\in(0,\infty)^{\U\setminus A}$,
$\|\Delta(tw)\|_1=O(t^{n+1})$ as $t\downarrow0$. Hence
\[
 0=[t^j]\Delta(tw)
  =\sum_{|\nu|=j}w^\nu[z^\nu]\Delta(z),
 \qquad 0\le j\le n.
\]
For each $j$, the polynomial in $w$ on the right vanishes
on the positive orthant. Thus $[z^\nu]\Delta(z)=0$ for
all $|\nu|\le n$.
\end{proof}

\section{The sign test and its termination}\label{sec:sign}
\begin{proof}[Proof of Theorem~\ref{thm:main}]
By Lemma~\ref{lem:analytic}, $F(q(z))$ is analytic near $z=0$.
For large $\lambda$, substitution of
$z(\lambda)^\nu=e^{-\lambda\nu\cdot\delta}$ in its absolutely
convergent Taylor series gives
\[
 v_\ell(\lambda)=F(q^\infty)+\sum_{\beta>0}C_\beta e^{-\lambda\beta},
 \qquad C_\beta=\sum_{\nu\cdot\delta=\beta}[z^\nu]F(q(z)).
\]
For each $B>0$,
\[
 \nu\cdot\delta\le B\quad\Longrightarrow\quad
 |\nu|\le\frac{\nu\cdot\delta}{\delta_*}\le\frac B{\delta_*}.
\]
Thus only finitely many multi-indices contribute up to exponent $B$.
In particular, Proposition~\ref{prop:jets} gives, for $0<\beta\le n\delta_*$,
\[
 C_\beta=\sum_{\substack{|\nu|\le n\\ \nu\cdot\delta=\beta}}
 [z^\nu]\bigl(\ell\cdot W_n(z)\bigr)=C_\beta^{(n)}.
\]
Proposition~\ref{prop:window-taylor-recursion} computes these
coefficients by finite linear algebra.

Under $q^\infty$, each successful step gains $a$ in projection, and
the first attempt in a regeneration cycle succeeds with probability
$p$. Thus \eqref{eq:regen-velocity} and reflection symmetry at zero
bias give
\[
 \lim_{\lambda\to\infty}v_\ell(\lambda)
 =F(q^\infty)=\frac{\E_{q^\infty}[\ell\cdot X_\tau]}{T_{\rm r}}
 \ge\frac{ap}{T_{\rm r}}>0=v_\ell(0).
\]
If all $C_\beta$ vanished, $v_\ell$ would be constant on a half-line
and hence on $\R$ by real analyticity
(Lemma~\ref{lem:analytic} and \eqref{eq:tilt}), contradicting this
inequality. By local finiteness, we may set
\[
 \beta_0=\min\{\beta>0:C_\beta\ne0\},\qquad
 n_0=\left\lceil\frac{\beta_0}{\delta_*}\right\rceil.
\]
Since $(n_0-1)\delta_*<\beta_0\le n_0\delta_*$ and
$C_{\beta_0}^{(n)}=C_{\beta_0}=:C\ne0$ for $n\ge n_0$,
the test stops at stage $n_0$.

The differentiated Taylor series converges absolutely at any
sufficiently large $\lambda_0$. For $\lambda\ge\lambda_0$,
\[
 \sum_{\beta\ge\beta_0}\beta|C_\beta|e^{-\lambda(\beta-\beta_0)}
 \le e^{\lambda_0\beta_0}\sum_{\beta\ge\beta_0}
 \beta|C_\beta|e^{-\lambda_0\beta}<\infty.
\]
Termwise differentiation and dominated convergence give
\[
 \lim_{\lambda\to\infty} e^{\lambda\beta_0}v_\ell'(\lambda)
 =-\lim_{\lambda\to\infty}
   \sum_{\beta\ge\beta_0}\beta C_\beta e^{-\lambda(\beta-\beta_0)}
 =-\beta_0 C.
\]
This proves \eqref{eq:main-asymptotic} and the asserted signs.
\end{proof}

\begin{proof}[Proof of Corollary~\ref{cor:semialg}]
Fix $(d,\ell)$ and work over the ordered field
$K=\mathbb Q(\ell_1,\ldots,\ell_d)$. The gaps belong to $K$, so
exact comparisons in $K$ order the represented exponents
$\beta_1<\beta_2<\cdots$ and identify each group in
\eqref{eq:group-main}. By Proposition~\ref{prop:window-taylor-recursion},
on $\Omega=(0,\infty)\times(0,1)$ we may write
\[
 C_{\beta_j}=\frac{N_j}{D_j},\qquad N_j,D_j\in K[\mu,p],\qquad
 D_j(\mu,p)\ne0.
\]
Thus $P_j:=D_j^2 C_{\beta_j}=N_jD_j\in K[\mu,p]$ and
$\operatorname{sgn}P_j=\operatorname{sgn}C_{\beta_j}$ on $\Omega$.

By the Hilbert basis theorem \cite[Theorem~7.5 and Corollary~7.6]{AM1969}, the ideals
$(P_1,\ldots,P_j)$ stabilize. For some $b$, therefore,
\[
 \Omega\cap\bigcap_{j=1}^b\{P_j=0\}
 =\Omega\cap\bigcap_{j\ge1}\{P_j=0\}=\varnothing,
\]
where the last equality is Theorem~\ref{thm:main}. Quantifier elimination over $\mathbb R$
\cite[Sections~1.2 and~2]{Basu2017} tests each finite intersection for emptiness using
arithmetic and sign comparisons in $K$. Stop at the first empty one.
For $(\mu,p)\in\Omega$, put $j_*=\min\{1\le j\le b:P_j(\mu,p)\ne0\}$.
By Theorem~\ref{thm:main}, for all sufficiently large $\lambda$,
\[
 \operatorname{sgn}v_\ell'(\lambda)
 =-\operatorname{sgn}C_{\beta_{j_*}}
 =-\operatorname{sgn}P_{j_*}(\mu,p),
\]
which gives the stated regions.
\end{proof}

\begin{corollary}\label{cor:norm}
Under the assumptions of Theorem~\ref{thm:main}, set
\[
 C_{\beta,\mathrm{norm}}^{(n)}
 =\sum_{\substack{|\nu|\le n\\ \nu\cdot\delta=\beta}}
   [z^\nu]\sum_{i=1}^d (W_n(z)_i)^2,
 \qquad 0<\beta\le n\delta_*.
\]
The test of Theorem~\ref{thm:main} with these coefficients terminates
at a first nonzero coefficient $C$, and
\[
 \operatorname{sgn}\!\left(\frac{d}{d\lambda}\|V(q(\lambda))\|_2\right)
 =-\operatorname{sgn}C
 \qquad\text{for all sufficiently large }\lambda.
\]
For fixed $(d,\ell)$, there exist $P_1,\ldots,P_b\in\mathbb R[\mu,p]$
such that for every $(\mu,p)\in(0,\infty)\times(0,1)$,
\[
 j_*=\min\{1\le j\le b:P_j(\mu,p)\ne0\}
 \quad\text{exists},\qquad
 \operatorname{sgn}C=\operatorname{sgn}P_{j_*}(\mu,p).
\]
Thus the regions of eventual strict increase and decrease are
semialgebraic.
\end{corollary}

\begin{proof}
Put $G(q)=\sum_{i=1}^d V_i(q)^2$. By Lemma~\ref{lem:analytic},
$G$ is holomorphic near the attempt simplex. For $|\nu|\le n$,
the Cauchy product and Proposition~\ref{prop:jets} give
\[
 \begin{aligned}
 [z^\nu]G(q(z))
 &=\sum_{i=1}^d\sum_{\alpha+\gamma=\nu}
  [z^\alpha]V_i(q(z))\,[z^\gamma]V_i(q(z))\\
 &=\sum_{i=1}^d[z^\nu]\bigl(W_n(z)_i\bigr)^2.
 \end{aligned}
\]
By the proof of Theorem~\ref{thm:main},
\[
 0=G(q(\lambda))\big|_{\lambda=0}<(\ell\cdot V(q^\infty))^2\le G(q^\infty).
\]
The same argument for the grouped coefficients applies to
$G(q(\lambda))=\|V(q(\lambda))\|_2^2$. For all sufficiently large
$\lambda$, $G(q(\lambda))>0$ and
\[
 \frac{d}{d\lambda}\|V(q(\lambda))\|_2
 =\frac{1}{2\sqrt{G(q(\lambda))}}\frac{d}{d\lambda}G(q(\lambda)),
\]
so the two derivatives have the same sign.
By Proposition~\ref{prop:window-taylor-recursion}, the grouped
coefficients are rational in $(\mu,p)$ with denominators nonvanishing
on $(0,\infty)\times(0,1)$. Applying the construction of
Corollary~\ref{cor:semialg} to these coefficients proves the claim.

\end{proof}

\begin{remark}
At $p=0$, $v_\ell\equiv0$. At $p=1$, every attempt succeeds. Since attempts occur
at rate one, \eqref{eq:tilt} gives
\[
 v_\ell(\lambda)
 =\sum_{u\in\U}q_u(\lambda)(\ell\cdot u)
 =\frac{d}{d\lambda}\log\!\sum_{u\in\U}e^{\lambda\ell\cdot u}.
\]
Differentiating once more, we obtain
\[
 v_\ell'(\lambda)
 =\frac{d^2}{d\lambda^2}\log\!\sum_{u\in\U}e^{\lambda\ell\cdot u}
 =\operatorname{Var}_{q(\lambda)}(\ell\cdot u)>0.
\]
Indeed, for every finite $\lambda$,
\[
 \sum_{u\in A}q_u(\lambda)>0,\qquad
 \sum_{u\in -A}q_u(\lambda)>0,
\]
so $\ell\cdot u$ takes the distinct values $a$ and $-a$ with positive probability.
\end{remark}

\section{Projected speed by direction}
\label{sec:oriented}
\subsection{Two distinct positive coordinate magnitudes}

Suppose the two largest elements of $\{|\ell_i|:1\le i\le d\}$
are $a>b>0$. Set $S=\{u\in\U:\ell\cdot u=b\}$ and $m=|S|$.
For $\lambda>0$, $u\in\U\setminus A$, and $v\in A$, we have
\[
 \frac{q_u(\lambda)}{q_v(\lambda)}
 =e^{-\lambda(a-\ell\cdot u)}
 \le e^{-\lambda(a-b)},
\]
with equality if and only if $u\in S$.

\begin{definition}
Fix any bias direction $\ell \in \mathbb{R}^d$ with $\|\ell\|_2=1$,
and let $X^{q^\infty}$ denote the walk with attempt law $q^\infty$. Let $\one=(1,\ldots,1)^{\mathsf T}\in\mathbb R^{k+1}$.
Define the first successful jump time of $X^{q^\infty}$ by
\[\tau_{\rm exit} := \inf\bigl\{t>0 : X_t^{q^\infty} \ne X_{t-}^{q^\infty}\bigr\} = \inf\bigl\{t>0 : X_t^{q^\infty} \ne X_0^{q^\infty}\bigr\}.\]
Here $X_{t-}^{q^\infty}$ denotes the position immediately before time $t$. Until that jump, the number
of open outgoing edges in $A$ evolves by refreshes with birth--death
generator $L_k$ on $\{0,\ldots,k\}$, where
\[
\begin{alignedat}{2}
 L_k(j,j+1)&=\mu p(k-j) &&\qquad (0\le j\le k-1),\\
 L_k(j,j-1)&=\mu(1-p)j &&\qquad (1\le j\le k),\\
 (L_k\one)(j)&=0 &&\qquad (0\le j\le k).
\end{alignedat}
\]
With $j$ open edges in $A$, the successful jump rate is $B(j)=j/k$.
Use $B$ also for the multiplication operator $(Bf)(j)=B(j)f(j)$.
In the state order $0,\ldots,k$, this operator is represented by the
diagonal matrix $B=\frac{1}{k}\operatorname{diag}(0,1,\ldots,k)$.
Write $\pi_k=\operatorname{Bin}(k,p)$ for the unique stationary
distribution of the continuous-time Markov chain with generator $L_k$.
Write $\Prob_j$ and $\E_j$ for the law and expectation under
$q^\infty$ conditional on exactly $j$ of the $k$ initial
outgoing edges in $A$ being open. Let $\Prob_{\pi_k}$ be the
mixture of the $\Prob_j$ with weights $\pi_k(j)$.
For functions $f,h$ on $\{0,\ldots,k\}$, write $\pi_k f=\sum_{j=0}^k\pi_k(j)f(j)$, and $\langle f,h\rangle_{\pi_k}=\pi_k(\overline f h)$. Define 
\[
\E_{\pi_k}[Y]:=\sum_{j=0}^k\pi_k(j)\E_j[Y].
\]

\end{definition}

\begin{proposition}
The continuous-time Markov chain with generator $L_k$ is reversible
with stationary distribution $\pi_k$, and $B-L_k$ is positive definite on $L^2(\pi_k)$. The quantities
\begin{equation}\label{eq:rho-k}
 \mathcal H=B-L_k,\qquad g=\mathcal H^{-1}\one,\qquad T=\pi_k g,\qquad \rho_k=1+\frac{\pi_k(Bg^2)-p\pi_k(g^2)}{pT^2}
\end{equation}
are well defined. Moreover, $g(j)=\E_j\tau_{\rm exit}>0$ for
$0\le j\le k$, and $T=\E_{\pi_k}\tau_{\rm exit}$ is the mean
exit time from a fresh site.
\end{proposition}

\begin{proof}
For $0\le j<k$, the identity
$(k-j)\binom{k}{j}=(j+1)\binom{k}{j+1}$ gives the detailed balance relation
\[
c_j:=\pi_k(j)L_k(j,j+1)
=\pi_k(j)\mu p(k-j)
=\pi_k(j+1)\mu(1-p)(j+1)
=\pi_k(j+1)L_k(j+1,j)>0.
\]
\[
\begin{aligned}
(-L_kh)(i)
&=-L_k(i,i)h(i)-\sum_{m\ne i}L_k(i,m)h(m)\\
&=\sum_{m\ne i}L_k(i,m)h(i)-\sum_{m\ne i}L_k(i,m)h(m)
 =\sum_{m\ne i}L_k(i,m)\bigl(h(i)-h(m)\bigr),\\
\langle f,-L_kh\rangle_{\pi_k}
&=\sum_{i=0}^k\sum_{m\ne i}
  \pi_k(i)L_k(i,m)\overline{f(i)}\bigl(h(i)-h(m)\bigr)
 =\sum_{j=0}^{k-1}c_j\,
  \overline{\bigl(f(j+1)-f(j)\bigr)}
  \bigl(h(j+1)-h(j)\bigr).
\end{aligned}
\]
The last expression is conjugate symmetric in $f,h$ and is
nonnegative when $h=f$. Hence $-L_k$ is self-adjoint and
nonnegative on $L^2(\pi_k)$. Moreover, if $L_k f=0$, then $0=\langle f,-L_k f\rangle_{\pi_k}
=\sum_{j=0}^{k-1}c_j\lvert f(j+1)-f(j)\rvert^2$ forces $f(0)=\cdots=f(k)$ because every $c_j$ is positive.
Thus, $\ker(-L_k)=\operatorname{span}\{\one\}$. Since $B$ and $-L_k$ are positive semidefinite on $L^2(\pi_k)$,
\[
\langle f,\mathcal H f\rangle_{\pi_k}
=\langle f,Bf\rangle_{\pi_k}+\langle f,-L_kf\rangle_{\pi_k}
=\|B^{1/2}f\|_{\pi_k}^2+\|(-L_k)^{1/2}f\|_{\pi_k}^2
\ge 0.
\]
If $\mathcal H f=0$, both squared norms vanish, so $Bf=(-L_k)f=0$.
Conversely, these two equations imply $\mathcal H f=0$. Thus $\ker\mathcal H
=\ker B\cap\ker(-L_k)
=\ker B\cap\operatorname{span}\{\one\}$. For $f=c\one$ in this intersection, $0=\langle f,Bf\rangle_{\pi_k}
=|c|^2\pi_k B
=|c|^2p$, where
\[
\pi_k B
=\sum_{j=1}^k \frac{j}{k}\binom{k}{j}p^j(1-p)^{k-j}
=p\sum_{j=1}^k\binom{k-1}{j-1}p^{j-1}(1-p)^{k-j}
=p.
\]
Since $p>0$, we have $c=0$. Hence $\mathcal H$ is self-adjoint and
positive semidefinite with trivial kernel, so $\mathcal H>0$.
Killing at rate $B$ and integrating the survival probability give
\begin{equation}\label{eq:exit-time-representation}
g(j)=(\mathcal H^{-1}\one)(j)=\int_0^\infty(e^{-t\mathcal H}\one)(j)\,dt=\int_0^\infty\Prob_j(\tau_{\rm exit}>t)\,dt=\E_j[\tau_{\rm exit}]\ge1.
\end{equation}

For the second equality in \eqref{eq:exit-time-representation},
integrate $\frac{d}{dt}e^{-t\mathcal H}=-\mathcal H e^{-t\mathcal H}$
and use $\mathcal H>0$ to obtain
$\int_0^\infty e^{-t\mathcal H}\,dt=\mathcal H^{-1}$. For the third equality in \eqref{eq:exit-time-representation}, set
$u_t(j):=\Prob_j(\tau_{\rm exit}>t)$ and let $J_s$ be the number of
open forward edges at the starting vertex at time $s$. The rates $B(j)$ and $L_k(j,i)$ give the following first-order
probabilities under $\Prob_j$ as $h\downarrow0$. Given
$J_0=j$, we have
\[
\setlength{\arraycolsep}{4pt}
\begin{array}{@{}lcc@{}}
\hline
\text{Event} & \text{First-order contribution} & \text{Probability}\\
\hline
\tau_{\rm exit}\le h
  & \text{One successful attempt}
  & h(j/k)+o(h)=hB(j)+o(h)\\
\tau_{\rm exit}>h,\ J_h=i,\ i\ne j
  & \text{One refresh changing }j\text{ to }i
  & hL_k(j,i)+o(h)\\
\tau_{\rm exit}>h,\ J_h=j
  & \text{Complement of the preceding events}
  &1-hB(j)-h\sum_{i\ne j}L_k(j,i)+o(h)
\\
\hline
\end{array}
\]
For $i\ne j$, the definition of the generator gives
$\Prob_j(J_h=i)=hL_k(j,i)+o(h)$. For $i\ne j$, the event $\{J_h=i,\ \tau_{\rm exit}\le h\}$
requires at least one refresh among the $k$ forward edges at
the starting vertex and at least one jump attempt in $[0,h]$.
The refresh and attempt clocks are independent, with total
refresh rate $k\mu$ and attempt rate $1$. Hence
\[
\Prob_j(J_h=i,\ \tau_{\rm exit}\le h)
\le (1-e^{-k\mu h})(1-e^{-h})
\le k\mu h^2,
\]
where the last inequality follows from $1-e^{-x}\le x$ for
$x\ge0$. Hence
\[
\Prob_j(\tau_{\rm exit}>h,\ J_h=i)
=\Prob_j(J_h=i)-\Prob_j(\tau_{\rm exit}\le h,\ J_h=i)
=hL_k(j,i)+o(h).
\]
On $\{\tau_{\rm exit}>h\}$, the walk is still at the starting
vertex at time $h$. By the Markov property, the conditional
probability of surviving another $t$ units of time is $u_t(J_h)$.
Hence
\[
\begin{aligned}
u_{t+h}(j)
&=\sum_{i=0}^k u_t(i)\Prob_j(\tau_{\rm exit}>h,J_h=i)\\
&=u_t(j)\Prob_j(\tau_{\rm exit}>h)
 +\sum_{i\ne j}\bigl(u_t(i)-u_t(j)\bigr)\Prob_j(\tau_{\rm exit}>h,J_h=i)\\
&=u_t(j)\bigl(1-hB(j)\bigr)
 +\sum_{i\ne j}\bigl(u_t(i)-u_t(j)\bigr)hL_k(j,i)+o(h)\\
&=u_t(j)+h\sum_{i\ne j}L_k(j,i)\bigl(u_t(i)-u_t(j)\bigr)
 -hB(j)u_t(j)+o(h).
\end{aligned}
\]
Subtracting $u_t(j)$, dividing by $h$, and letting $h\downarrow0$
gives $\frac{d}{dt}u_t=(L_k-B)u_t=-\mathcal H u_t$ and $u_0=\one$.

Thus $u_t=e^{-t\mathcal H}\one$, so the two integrands in the
third equality agree. For the inequality in \eqref{eq:exit-time-representation}, the
first successful jump occurs at or after the first attempt,
whose waiting time has mean $1$. Hence $\E_j[\tau_{\rm exit}]\ge1$. At a fresh site
the initial count has law $\pi_k$, so $T=\E_{\pi_k}\tau_{\rm exit}$.
\end{proof}

\begin{theorem}\label{thm:oriented}
Under the above assumption $b>0$, the projected speed satisfies $v_\ell'(\lambda)>0$ for all sufficiently large $\lambda$ if and only if $\rho_k\ge b/a$. If $\rho_k<b/a$, then $v_\ell'(\lambda)<0$ for all sufficiently large $\lambda$. For $k=1$, the condition for eventual strict increase is
\begin{equation}\label{eq:unique-max-criterion}
 \frac{\mu^2-p(1-p)}{(\mu+1-p)^2}\ge\frac ba .
\end{equation}
\end{theorem}
\begin{proof}
Throughout the proof, put
\[
m=|S|,\qquad r=\frac ba,\qquad \gamma=1-r,\qquad
\delta=a-b,\qquad \pi_m=\operatorname{Bin}(m,p),\qquad
C(j')=\frac{j'}m.
\]
Write $\langle\cdot,\cdot\rangle$ for the inner product under
$\pi_k\otimes\pi_m$, also used for functions of the first count alone.
The operators $L_k$ and $L_m$ act on their respective counts, and
$B$ and $g$ are viewed as functions of the first count.

\emph{Step 1. The restricted walk and its speed.}
We use the renewal structure at successive heights to compute the
projected speed when attempts are restricted to $A\cup S$.
Give the directions in $A$ and $S$ total attempt probabilities
$1-\varepsilon$ and $\varepsilon$, respectively, uniformly within
each set. Let $N_v$ be the independent Poisson attempt clocks of
rates $q_\varepsilon(v)$, where
\[
q_\varepsilon(v)
=\frac{1-\varepsilon}{k}\mathbf1_{\{v\in A\}}
 +\frac{\varepsilon}{m}\mathbf1_{\{v\in S\}},
\qquad 0\le\varepsilon\le1.
\]
The directions in $A\cup S$ are orthonormal. Thus, with
$H(x)=\sum_{v\in A\cup S}v\cdot x$, every successful jump increases
$H$ by one. Set $\tau_0=0$ and
$\tau_n=\inf\{t\ge0:H(X_t)=n\}$ for $n\ge1$.

Up to and including the jump into height $n$, all queries depart
from sites of height less than $n$. Consequently, with
$X_{\tau_i}=0$ on $\{\tau_i=\infty\}$,
\[
\mathcal F_n:=\sigma\bigl((\tau_i,X_{\tau_i})_{0\le i\le n}\bigr)
\subseteq\sigma\Bigl((N_v(t))_{v\in A\cup S,\,t\ge0},\
(\eta_t(\{x,x+v\}))_{H(x)<n,\,v\in A\cup S,\,t\ge0}\Bigr).
\]
For each possible entry site $x$ at height $n$, the distinct outgoing
edges $\{x,x+v\}$, $v\in A\cup S$, lie outside the edge family on the
right. Stationarity and independence of the edge processes therefore
give independent Bernoulli-$p$ states at the entry time, conditionally
on $\mathcal F_n$.

In the joint natural filtration of the attempt and marked refresh
clocks, with the initial edge states included, $\tau_n$ is a stopping
time. On $\{\tau_n<\infty\}$, the strong Markov property gives future
attempt and refresh increments and marks that retain their original
laws and are independent of the history through $\tau_n$. Combining
this with the conditional law of the entry states gives
\[
\begin{aligned}
&\mathcal L\!\left(
 \bigl(\eta_{\tau_n+t}(\{X_{\tau_n},X_{\tau_n}+v\}),
       N_v(\tau_n+t)-N_v(\tau_n)\bigr)_
       {v\in A\cup S,\,t\ge0}
 \,\middle|\,\mathcal F_n\right)\\
&\qquad=
 \bigotimes_{v\in A\cup S}
 \left[
 \mathcal L\bigl((\eta_t(\{0,v\}))_{t\ge0}\bigr)
 \otimes\mathcal L\bigl((N_v(t))_{t\ge0}\bigr)
 \right].
\end{aligned}
\]

Between successive jumps, the counts of open edges in $A$ and $S$
evolve independently with generators $L_k$ and $L_m$. A successful
attempt ends the holding time, with rates $(1-\varepsilon)B$ and
$\varepsilon C$ for exits in $A$ and $S$, respectively. Hence the
negative killed generator is
\[
\mathcal K_\varepsilon
=(1-\varepsilon)B+\varepsilon C-L_k-L_m
=\mathcal H-L_m+\varepsilon W,
\qquad W=C-B.
\]
The operator $-L_k-L_m$ is nonnegative and its kernel consists of
constants. The killing rate is nonnegative and has mean $p>0$ under
$\pi_k\otimes\pi_m$, so $\mathcal K_\varepsilon$ is positive definite.
In particular, on $\{\tau_n<\infty\}$,
\[
\Prob(\tau_{n+1}-\tau_n>t\mid\mathcal F_n)
=\langle\one,e^{-t\mathcal K_\varepsilon}\one\rangle
\le e^{-t\lambda_{\min}(\mathcal K_\varepsilon)}.
\]
Starting from $\tau_0=0$, this bound gives $\tau_n<\infty$ almost
surely for every $n$. The joint conditional law above then makes
the successive holding-time and displacement pairs i.i.d.

Set
\[
R=\mathcal K_0^{-1},\qquad
g_\varepsilon=\mathcal K_\varepsilon^{-1}\one,\qquad
T(\varepsilon)=\langle\one,g_\varepsilon\rangle,\qquad
T_j=[\varepsilon^j]T(\varepsilon).
\]
Integrating the killed semigroup gives $T(\varepsilon)$ as the mean
holding time. Integrating the two exit rates gives exit probabilities
$(1-\varepsilon)\langle B,g_\varepsilon\rangle$ and
$\varepsilon\langle C,g_\varepsilon\rangle$. Their sum is
$\langle\mathcal K_\varepsilon\one,g_\varepsilon\rangle=1$.
Since the projected displacements on these exits are $a$ and $b$,
the renewal--reward formula gives
\begin{equation}\label{eq:oriented-speed}
\frac{U(\varepsilon)}a
=\frac{(1-\varepsilon)\langle B,g_\varepsilon\rangle
      +r\varepsilon\langle C,g_\varepsilon\rangle}{T(\varepsilon)}
=\frac{1-\gamma\varepsilon\langle C,g_\varepsilon\rangle}
       {T(\varepsilon)}.
\end{equation}

\emph{Step 2. The first-order coefficient.}
We compute $U'(0)$ and extend the formula to a single direction
on an axis unused by $A$.
Since $g$ depends only on the first count, $L_mg=0$. Thus
\[
\mathcal K_0g=(\mathcal H-L_m)g=\mathcal Hg=\one,\qquad
R\one=g,\qquad R^*=R,\qquad
T_0=\langle\one,g\rangle=\pi_k(g)=T.
\]
For sufficiently small $\varepsilon$, the Neumann expansion gives
\[
g_\varepsilon=(\mathcal K_0+\varepsilon W)^{-1}\one
=(I+\varepsilon RW)^{-1}R\one
=g-\varepsilon RWg+\varepsilon^2RWRWg+O(\varepsilon^3).
\]
Under the product law, $g$ and $C$ depend on separate counts, so $\pi_m(C)=p$ and $\langle C,g\rangle=\pi_m(C)\pi_k(g)=pT$.
Taking the coefficient of $\varepsilon$ in $T(\varepsilon)$, using
\eqref{eq:rho-k}, and differentiating \eqref{eq:oriented-speed} give
\begin{equation}\label{eq:oriented-linear}
\begin{aligned}
T_1&=-\langle\one,RWg\rangle=-\langle R\one,Wg\rangle
=-\langle g,(C-B)g\rangle\\
&=\pi_k(Bg^2)-\pi_m(C)\pi_k(g^2)=\pi_k(Bg^2)-p\pi_k(g^2),\\[2pt]
\frac{T_1}{T^2}&\overset{\eqref{eq:rho-k}}{=}p(\rho_k-1),\\[2pt]
U'(0)&=-\frac{aT_1}{T^2}-\frac{a\gamma}{T}\langle C,g\rangle
=a\left(-\frac{T_1}{T^2}-\gamma p\right)\\
&=-ap(\rho_k-1+\gamma)=p(b-a\rho_k).
\end{aligned}
\end{equation}
The single-direction calculation applies to any $\ell$, even if
there is no second positive projection. For a single direction
$u$ on an axis unused by $A$, the directions
in $A\cup\{u\}$ are orthonormal. The height used in Step~1 therefore
still increases by one at each allowed jump:
\[
\sum_{w\in A\cup\{u\}}w\cdot(x+v)
-\sum_{w\in A\cup\{u\}}w\cdot x
=1,\qquad v\in A\cup\{u\}.
\]
The same calculation applies with $m=1$ and with $\ell\cdot u$ in
place of $b$, including when $\ell\cdot u\le0$. Thus
\[
S=\{u\},\qquad m=1,\qquad
\gamma=1-\frac{\ell\cdot u}{a}
\quad\Longrightarrow\quad
U'(0)=p(\ell\cdot u-a\rho_k).
\]

\emph{Step 3. The second-order coefficient.}
We prove that $[\varepsilon^2]U(\varepsilon)<0$, which we will
use when the linear term vanishes at $b=a\rho_k$.
Put
\[
w=(p-B)g,\qquad P=\mathcal H+\mu I_k,\qquad
\sigma^2=\pi_m((C-p)^2)=\frac{p(1-p)}m,
\]
where $I_k$ is the identity on the first count. The decomposition
$Wg=w+(C-p)g$ splits $Wg$ into a function of the first count and a
component centered in the second count. In fact,
\[
\pi_m(C-p)=0,\qquad
L_m(C-p)(j')
=\frac{\mu}{m}\bigl(p(m-j')-(1-p)j'\bigr)
=-\mu\bigl(C(j')-p\bigr).
\]
Since $\mathcal K_0=\mathcal H-L_m$, its action on the two components
gives
\[
\begin{gathered}
\mathcal K_0\mathcal H^{-1}w=w,\qquad
\mathcal K_0\bigl((C-p)P^{-1}g\bigr)
=(C-p)(\mathcal H+\mu I_k)P^{-1}g=(C-p)g,\\
RWg=\mathcal H^{-1}w+(C-p)P^{-1}g.
\end{gathered}
\]
Write $I=\langle\one,P^{-1}g\rangle$ and
$J=\langle g,P^{-1}g\rangle$. The two components are orthogonal because
$\pi_m(C-p)=0$. Taking coefficients in the expansion from Step~2 gives
\[
\begin{aligned}
T_2
&=\langle\one,RWRWg\rangle
=\langle g,WRWg\rangle
=\langle Wg,RWg\rangle
=\langle w,\mathcal H^{-1}w\rangle+\sigma^2J,\\
\langle C-p,g\rangle&=0,\qquad
[\varepsilon]\langle C-p,g_\varepsilon\rangle
=-\langle C-p,RWg\rangle=-\sigma^2I.
\end{aligned}
\]
Separating the mean $p$ from $C$ in \eqref{eq:oriented-speed} gives
$U(\varepsilon)/a=1/T(\varepsilon)-\gamma p\varepsilon
-(\gamma\varepsilon/T(\varepsilon))\langle C-p,g_\varepsilon\rangle$.
The reciprocal of the mean holding time expands as
$1/T(\varepsilon)=1/T-\varepsilon T_1/T^2
+\varepsilon^2(T_1^2-TT_2)/T^3+O(\varepsilon^3)$.
The centered expectation starts at order $\varepsilon$, so its
contribution to the quadratic coefficient is $\gamma\sigma^2 I/T$.
Substituting the expression for $T_2$ yields
\begin{equation}\label{eq:oriented-quadratic-split}
[\varepsilon^2]\frac{U(\varepsilon)}a
=\frac{T_1^2-TT_2}{T^3}+\frac{\gamma\sigma^2I}{T}
=\frac{T_1^2-T\langle w,\mathcal H^{-1}w\rangle}{T^3}
-\frac{\sigma^2}{T^2}(J-\gamma TI).
\end{equation}

The first term is the coefficient obtained by setting $C=p$.
Since $T_1=-\langle\one,RWg\rangle
=-\langle\one,\mathcal H^{-1}w\rangle$, Cauchy--Schwarz gives
\[
T_1^2
=\bigl|\langle\mathcal H^{-1/2}\one,\mathcal H^{-1/2}w\rangle\bigr|^2
\le\langle\one,\mathcal H^{-1}\one\rangle\langle w,\mathcal H^{-1}w\rangle
=T\langle w,\mathcal H^{-1}w\rangle.
\]
Thus the first term in \eqref{eq:oriented-quadratic-split} is
nonpositive. For the centered term, put
$X=\langle g,g\rangle\ge\langle\one,g\rangle^2=T^2$.
The identity $\mathcal Hg=\one$ gives $Pg=\one+\mu g$, hence
\[
I=\langle Pg-\mu g,P^{-1}g\rangle=X-\mu J,\qquad
\langle g,Pg\rangle=T+\mu X.
\]
A second application of Cauchy--Schwarz gives
\[
X^2
=\bigl|\langle P^{1/2}g,P^{-1/2}g\rangle\bigr|^2
\le\langle g,Pg\rangle\langle g,P^{-1}g\rangle
=(T+\mu X)J.
\]
Consequently $XI=X^2-\mu XJ\le TJ$. Since $\gamma\in(0,1)$ and $J>0$,
\[
J-\gamma TI
\ge\left(1-\frac{\gamma T^2}{X}\right)J
\ge(1-\gamma)J=rJ>0.
\]
Combining the two bounds in \eqref{eq:oriented-quadratic-split} gives $[\varepsilon^2]\frac{U(\varepsilon)}a
\le-\frac{\sigma^2rJ}{T^2}<0$.

For $k=1$ and $r=\rho_1$, Appendix~\ref{sec:axis-quadratic}
gives the explicit value of $[\varepsilon^2](U(\varepsilon)/a)$.

\emph{Step 4. The sign for the full walk.}
We restore the remaining directions and identify the first
nonzero term in the expansion of $v_\ell(\lambda)-a/T$.
Along the bias curve, put $x=e^{-\delta\lambda}$ and
$y_u=e^{-(a-\ell\cdot u)\lambda}$ for $u\notin A\cup S$.
Write $q(x,y)$ for the attempt law in \eqref{eq:normalized} with
relative weights $z_s=x$ for $s\in S$ and $z_u=y_u$ for
$u\notin A\cup S$. Setting $y=0$ gives total attempt mass
$mx/(k+mx)$ on $S$, so $F(q(x,0))=U\bigl(mx/(k+mx)\bigr)$.
For $u\notin A\cup S\cup(-A)$, its axis is unused by $A$. Setting
$x=0$ and all coordinates of $y$ other than $y_u$ to zero gives
attempt mass $y_u/(k+y_u)$ on $u$. The single-direction formula
following \eqref{eq:oriented-linear} therefore gives
\[
\left.\partial_{y_u}F(q(x,y))\right|_{(0,0)}
=p(\ell\cdot u-a\rho_k)
 \left.\frac{d}{dy_u}\frac{y_u}{k+y_u}\right|_{y_u=0}
=\frac pk(\ell\cdot u-a\rho_k).
\]

By Lemma~\ref{lem:analytic}, Taylor expansion in $y$ at fixed $x$
and expansion of the linear coefficients at $x=0$ give
\[
\begin{aligned}
F(q(x,y))
&=F(q(x,0))
 +\sum_{u\notin A\cup S}
   \left.\partial_{y_u}F(q(x,y))\right|_{y=0}y_u
 +O(\|y\|_1^2)\\
&=F(q(x,0))
 +\sum_{u\notin A\cup S}
   \left.\partial_{y_u}F(q(x,y))\right|_{(0,0)}y_u
 +O\!\left(x\|y\|_1+\|y\|_1^2\right).
\end{aligned}
\]
Along the bias curve, $\ell\cdot u<b$ for $u\notin A\cup S$, so
$\|y\|_1=o(x)$. Moreover, $y_u/x^2=e^{-2b\lambda}\to0$ for
$u\in-A$. Hence the remainder and the linear terms from $-A$ are
$o(x^2)$, and
\[
v_\ell(\lambda)
=U\!\left(\frac{mx}{k+mx}\right)
+\frac pk\sum_{u\notin A\cup S\cup(-A)}
 (\ell\cdot u-a\rho_k)y_u+o(x^2).
\]
Substituting
\[
\frac{mx}{k+mx}
=\frac mkx-\left(\frac mk\right)^2x^2+O(x^3)
\]
into the Taylor expansion of $U$ gives
\[
U\!\left(\frac{mx}{k+mx}\right)
=\frac aT+\frac mkU'(0)x
+\left(\frac mk\right)^2
 \bigl([\varepsilon^2]U(\varepsilon)-U'(0)\bigr)x^2+O(x^3).
\]
If $b\ne a\rho_k$, the linear term is nonzero and all the $y_u$
are $o(x)$. Consequently \eqref{eq:oriented-linear} gives
\[
v_\ell(\lambda)-\frac aT
=\frac{mp}{k}(b-a\rho_k)x+o(x).
\]
By Theorem~\ref{thm:main},
$\operatorname{sgn}v_\ell'(\lambda)
=-\operatorname{sgn}(b-a\rho_k)$ for all sufficiently large $\lambda$.

If $b=a\rho_k$, then $U'(0)=0$, and Step~3 gives
\[
v_\ell(\lambda)-\frac aT
=\left(\frac mk\right)^2[\varepsilon^2]U(\varepsilon)\,x^2
+\frac pk\sum_{u\notin A\cup S\cup(-A)}
 (\ell\cdot u-b)y_u+o(x^2),
\qquad [\varepsilon^2]U(\varepsilon)<0.
\]
Every displayed $y_u$ has a strictly negative coefficient. Set
\[
c=\max\{\ell\cdot u:u\in\U,\ \ell\cdot u<b\},
\qquad \alpha=\min\{2\delta,a-c\}.
\]
Since the directions in $-S$ have projection $-b$, we have
$c\ge-b>-a$. Therefore the directions with projection $c$ occur
in the displayed sum, and
\[
\lim_{\lambda\to\infty}e^{\alpha\lambda}
\left(v_\ell(\lambda)-\frac aT\right)
=\left(\frac mk\right)^2[\varepsilon^2]U(\varepsilon)
 \mathbf1_{\{2\delta\le a-c\}}
+\frac pk(c-b)\bigl|\{u\in\U:\ell\cdot u=c\}\bigr|
 \mathbf1_{\{a-c\le2\delta\}}
<0.
\]
At least one contribution is present, and both are negative when
$2\delta=a-c$. Thus $\alpha$ is the first nonzero exponent.
Theorem~\ref{thm:main} gives $v_\ell'(\lambda)>0$ for all
sufficiently large $\lambda$.

\emph{Step 5. The explicit criterion for $k=1$.}
We solve the two-state system for $g$ and express $\rho_1$
in terms of $\mu$ and $p$.
By Step~4, $v_\ell'(\lambda)$ is eventually positive if
$r\le\rho_1$ and eventually negative if $r>\rho_1$. Put $h=1-p$.
For a single forward edge, the equation $\mathcal Hg=\one$ reads
\[
\begin{pmatrix}
\mu p&-\mu p\\
-\mu h&1+\mu h
\end{pmatrix}
\begin{pmatrix}g(0)\\g(1)\end{pmatrix}
=\begin{pmatrix}1\\1\end{pmatrix}.
\]
The first row gives $g(0)-g(1)=1/(\mu p)$. Substituting this
difference into the second row gives
\[
g(1)=1+\frac hp=\frac1p,\qquad
g(0)=g(1)+\frac1{\mu p}=\frac{\mu+1}{\mu p},\qquad
T=hg(0)+pg(1)=\frac{\mu+h}{\mu p}.
\]
Since $B(0)=0$ and $B(1)=1$, substitution in \eqref{eq:rho-k} gives
\[
\rho_1
=1+\frac{pg(1)^2-p\bigl(hg(0)^2+pg(1)^2\bigr)}{pT^2}
=1+\frac{h\bigl(g(1)^2-g(0)^2\bigr)}{T^2}
=1-\frac{h(2\mu+1)}{(\mu+h)^2}
=\frac{\mu^2-ph}{(\mu+h)^2}.
\]
Together with the sign criterion from Step~4, this proves
\eqref{eq:unique-max-criterion}.

Multiplying $\rho_1\ge r$ by $(\mu+h)^2$ and completing the square
gives
\[
\begin{aligned}
\rho_1\ge r
&\iff \mu^2-ph\ge r(\mu+h)^2\\
&\iff (1-r)\mu^2-2rh\mu-ph-rh^2\ge0\\
&\iff \bigl((1-r)\mu-rh\bigr)^2\ge rh^2+(1-r)ph.
\end{aligned}
\]
Since $0<r<1$ and $\mu>0$, we have $(1-r)\mu-rh>-rh>-\sqrt{rh^2+(1-r)ph}$.
Thus the squared inequality is equivalent to
$(1-r)\mu-rh\ge\sqrt{rh^2+(1-r)ph}$. Dividing by $1-r>0$ gives
\begin{equation}\label{eq:unique-max-mu}
\mu\ge\frac{rh+\sqrt{rh^2+(1-r)ph}}{1-r}.
\end{equation}
\end{proof}

\begin{remark}[Fast and slow refresh]\label{rem:refresh-limits}
Fix $k\ge1$ and $0<p<1$. At a site with $j\ge1$ open forward edges,
choose one initially open edge in direction $u$. Let $\tau^{(u)}$ be
the first successful attempt along this edge when all other attempts
are ignored. Using the same edge process and attempt clock gives
$\tau_{\rm exit}\le\tau^{(u)}$. The retained attempts have rate $1/k$,
so in time units of length $k$ the attempt rate is one and the
refresh rate is $k\mu$. The one-edge calculation in the proof of
Theorem~\ref{thm:oriented} therefore gives
\[
0<g(j)=\E_j[\tau_{\rm exit}]
\le\E_j[\tau^{(u)}]
=k\,\E_j[\tau^{(u)}/k]
=\frac{k}{p},
\qquad 1\le j\le k.
\]

Evaluating $\mathcal Hg=\one$ at $0$ and using the stationarity of
$\pi_k$ gives
\[
1=k\mu p\bigl(g(0)-g(1)\bigr),\qquad
s:=g(0)-g(1)=\frac1{k\mu p},\qquad
1=\pi_k(\mathcal Hg)=\pi_k(Bg).
\]
Every term in the sum for $\pi_k(Bg)$ is nonnegative. Thus
\[
0<g(j)\le
\min\!\left\{\frac{k}{p},\frac{1}{\pi_k(j)B(j)}\right\},
\qquad 1\le j\le k.
\]
In particular, as $\mu\downarrow0$, $g(0)=s+O(1)$ and all $g(j)$
with $j\ge1$ stay bounded. Writing $\omega=\pi_k(0)=(1-p)^k$, we obtain
\[
\begin{aligned}
T&=\omega g(0)+\sum_{j=1}^k\pi_k(j)g(j)=\omega s+O(1),\\
\pi_k(g^2)&=\omega g(0)^2+\sum_{j=1}^k\pi_k(j)g(j)^2
=\omega s^2+O(s),\qquad
0\le\pi_k(Bg^2)\le(k/p)\pi_k(Bg)=k/p.
\end{aligned}
\]
Since $s\to\infty$, substitution in \eqref{eq:rho-k} gives
\[
\lim_{\mu\downarrow0}\rho_k
=1+\lim_{\mu\downarrow0}\frac{\pi_k(Bg^2)}{pT^2}
 -\lim_{\mu\downarrow0}\frac{\pi_k(g^2)}{T^2}
=1-\omega^{-1}=1-(1-p)^{-k}.
\]

For fast refresh, the birth--death rates give
$(L_kB)(j)=\frac{\mu}{k}\bigl(p(k-j)-(1-p)j\bigr)=\mu\bigl(p-B(j)\bigr)$,
so $\mathcal HB=B^2+\mu B-\mu p\one$. The killed-semigroup
representation makes $\mathcal H^{-1}$ order preserving. Applying it
to $0\le B^2\le B$ and using $\mathcal H\one=B$ gives
$0\le B+\mu(pg-\one)=\mathcal H^{-1}B^2\le\mathcal H^{-1}B=\one$.
Since $0\le B\le1$, we have
$\|g-p^{-1}\one\|_\infty\le(\mu p)^{-1}$. Thus, as $\mu\to\infty$,
\[
T\longrightarrow p^{-1},\qquad
\pi_k(Bg^2)\longrightarrow p^{-2}\pi_k(B)=p^{-1},\qquad
p\pi_k(g^2)\longrightarrow p^{-1}.
\]
The numerator of the correction term in \eqref{eq:rho-k} therefore
tends to zero, and $\lim_{\mu\to\infty}\rho_k=1$.
\end{remark}

\begin{remark}\label{rem:limiting-speed}
As $\lambda\to\infty$, the attempt law converges to the uniform
law on $A$:
\[
q_u(\lambda)
=\frac{e^{-(a-\ell\cdot u)\lambda}}
 {\sum_{v\in\U}e^{-(a-\ell\cdot v)\lambda}}
\longrightarrow \frac1k\mathbf1_{\{u\in A\}}=q_u^\infty.
\]
Continuity of $V$ (Lemma~\ref{lem:analytic}) therefore gives
\[
v_\ell(\infty)=\lim_{\lambda\to\infty}\ell\cdot V(q(\lambda))
=\ell\cdot V(q^\infty).
\]
Under $q^\infty$, the oriented construction gives mean holding time
$T$. The outgoing edge processes and attempt clocks are exchangeable
among the directions in $A$, so each direction has probability $1/k$
of being the direction of the next successful jump. The
renewal--reward formula then gives
\[
V(q^\infty)
=\frac{\E[X_{\tau_{\rm exit}}-X_0]}{\E[\tau_{\rm exit}]}
=\frac1{kT}\sum_{u\in A}u,
\qquad
v_\ell(\infty)=\frac1{kT}\sum_{u\in A}\ell\cdot u=\frac aT,
\]
where the expectations are under $q^\infty$ with the stationary
initial environment. For $k=1$, the speed in the sole allowed
direction is $1/T=\mu p/(\mu+1-p)$, as in
\cite[Lemma~4.4]{AGSS2024}. The projected speed is therefore
$v_\ell(\infty)=a\mu p/(\mu+1-p)$.
\end{remark}
\subsection{Neutral attempts for equal nonzero coordinate magnitudes}\label{sec:neutral}

Suppose that $|\ell_i|\in\{0,a\}$ for every $i$ and that $k<d$.
Then $\#\{u\in\U:\ell\cdot u=0\}=2(d-k)$, and
\[
 e^{-(a-\ell\cdot u)\lambda}
 =\begin{cases}
  1,                 & u\in A,\\
  e^{-a\lambda},     & \ell\cdot u=0,\\
  e^{-2a\lambda},    & u\in -A.
 \end{cases}
\]
For each neutral direction $u$, setting $z_v=0$ for $v\notin A\cup\{u\}$ gives
$\varepsilon=z_u/(k+z_u)=z_u/k+O(z_u^2)$. By the single-direction formula
following \eqref{eq:oriented-linear} and linearity of the differential,
\[
v_\ell(\lambda)=\frac aT+\frac pk\,e^{-a\lambda}\sum_{\substack{u\in\U\\ \ell\cdot u=0}}(\ell\cdot u-a\rho_k)+O(e^{-2a\lambda})=\frac aT-\frac{2(d-k)ap\rho_k}{k}\,e^{-a\lambda}+O(e^{-2a\lambda}).
\]
Thus, by Theorem~\ref{thm:main}, if $\rho_k\ne0$, then
$\operatorname{sgn}v_\ell'(\lambda)=\operatorname{sgn}\rho_k$
for all sufficiently large $\lambda$. For $k=1$, this recovers
the axial first-order term of \cite[Proposition~4.1]{AGSS2024}.
If $\rho_k=0$, the linear term of $e^{-a\lambda}$ vanishes. At $\rho_k=0$, let $C_{\rm n}$ and $C_{\rm r}$ denote the quadratic
neutral and linear reverse coefficients, respectively. Their
contributions to the speed expansion are $C_{\rm n}(e^{-a\lambda})^2+C_{\rm r}e^{-2a\lambda}
=(C_{\rm n}+C_{\rm r})e^{-2a\lambda}$.

The next two propositions establish $C_{\rm n}<0$ and $C_{\rm r}<0$,
respectively.
\begin{proposition}\label{prop:neutral-quadratic}
Let $U_{\rm n}(\varepsilon)$ be the projected speed under the attempt law
\[
q_\varepsilon(u)=\frac{1-\varepsilon}{k}\mathbf 1_A(u)+\frac{\varepsilon}{2(d-k)}\mathbf 1_{\{\ell\cdot u=0\}},\qquad u\in\U.
\]
Then $\rho_k=0\implies[\varepsilon^2]U_{\rm n}(\varepsilon)<0$.
\end{proposition}

\begin{proof}
It suffices to consider $0\le\varepsilon<1$ throughout the proof.
\emph{Step 1. Entry into a fresh layer.}
We show that, conditional on the observed past, the neutral and
forward edges in the new layer have independent Bernoulli$(p)$ states.
Put $I_*=\{i:|\ell_i|=a\}$, write $x_{I_*}=(x_i)_{i\in I_*}$, and set
$h(x)=\sum_{i\in I_*}\operatorname{sgn}(\ell_i)x_i$. Let $\sigma_0=0$ and
$\sigma_{n+1}=\inf\{t>\sigma_n:X_t-X_{t-}\in A\}$. On
$\{\sigma_n<\infty\}$, define $\Lambda_*=\{x\in\Z^d:x_{I_*}=0\}$ and
$\Lambda_n=X_{\sigma_n}+\Lambda_*$. Then $\Lambda_n\cong\Z^{d-k}$ and
\[
\sigma_n\le t<\sigma_{n+1}
\quad\Longrightarrow\quad
(X_t)_{I_*}=(X_{\sigma_n})_{I_*},\qquad h(X_t)=n.
\]
Let $t_m$ and $u_m$ be the time and direction of the $m$th attempt. Set
\[
\begin{gathered}
\mathcal Q_n
=\bigl\{\{X_{t_m-},X_{t_m-}+u_m\}:m\ge1,\ t_m\le\sigma_n\bigr\},\\
\mathcal E_n
=\bigl\{\{x,x+u\}:x\in\Lambda_n,\ u\in\U,\
\ell\cdot u\in\{0,a\}\bigr\}.
\end{gathered}
\]
For $n\ge1$, every attempt through $\sigma_n$ departs from a site of
height at most $n-1$. Since $\mathcal Q_0=\varnothing$, we have
\[
e\in\mathcal Q_n\ \Longrightarrow\ \min_{x\in e}h(x)<n,
\qquad
e\in\mathcal E_n\ \Longrightarrow\ \min_{x\in e}h(x)=n,
\qquad
\mathcal Q_n\cap\mathcal E_n=\varnothing.
\]

Figure~\ref{fig:fresh-layer} illustrates this separation for $n=3$.

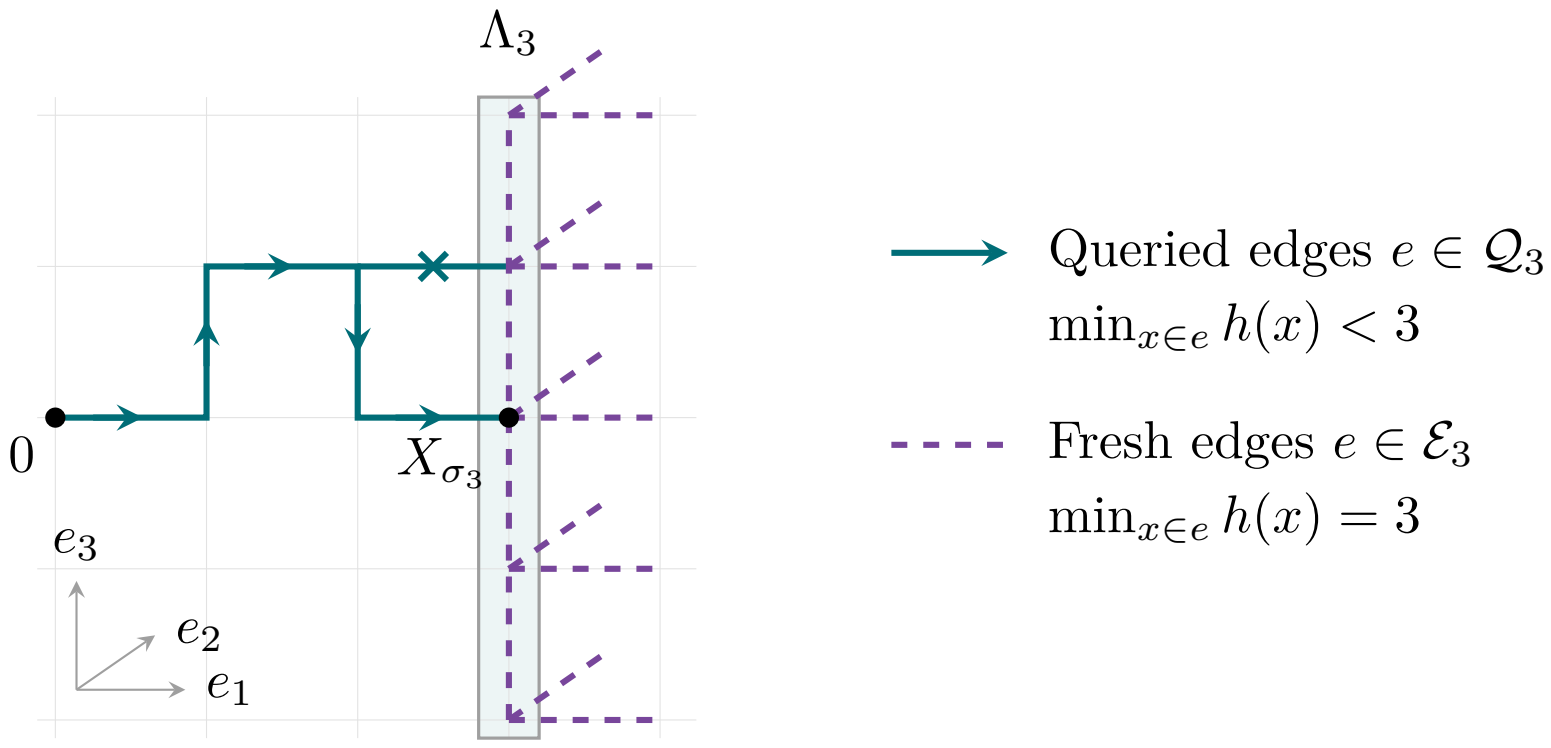
\begin{figure}[htbp]
\centering
\definecolor{windowteal}{HTML}{006D77}
\definecolor{windowpurple}{HTML}{78469B}
\begin{tikzpicture}[
  x=1cm,y=1cm,font=\small,>=stealth,
  outward/.style={draw=windowteal,line width=1.15pt},
  back/.style={draw=windowpurple,line width=1.15pt,dashed}
]
  \coordinate (O) at (-2,0);
  \coordinate (X) at (1,0);

  \fill[windowteal!7] (.80,-2.12) rectangle (1.20,2.12);
  \foreach \k in {-2,-1,0,1,2}{
    \draw[gray!23,very thin] (\k,-2.12)--(\k,2.12);
    \draw[gray!23,very thin] (-2.12,\k)--(2.24,\k);
  }
  \draw[gray!75,line width=.6pt] (.80,-2.12) rectangle (1.20,2.12);
  \node[above,yshift=4pt] at (1,2.12) {$\Lambda_3$};

  \draw[outward] (O)--(-1,0)--(-1,1)--(0,1)--(0,0)--(X);
  \draw[outward,->] (-1.75,0)--(-1.42,0);
  \draw[outward,->] (-1,.34)--(-1,.65);
  \draw[outward,->] (-.75,1)--(-.42,1);
  \draw[outward,->] (0,.75)--(0,.42);
  \draw[outward,->] (.25,0)--(.58,0);
  \draw[outward] (0,1)--(1,1);
  \draw[outward] (.41,.91)--(.59,1.09) (.41,1.09)--(.59,.91);

  \draw[back] (1,-2)--(1,2);
  \foreach \j in {-2,-1,0,1,2}{
    \draw[back] (1,\j)--(2,\j);
    \draw[back] (1,\j)--++(.65,.45);
  }
  \foreach \P in {O,X}
    \fill (\P) circle[radius=1.9pt];
  \node[below left] at (O) {$0$};
  \node[below left] at (X) {$X_{\sigma_3}$};

  \draw[gray!75,->] (-1.86,-1.80)--++(.72,0) node[right,black] {$e_1$};
  \draw[gray!75,->] (-1.86,-1.80)--++(.52,.36) node[right,black] {$e_2$};
  \draw[gray!75,->] (-1.86,-1.80)--++(0,.72) node[above,black] {$e_3$};

  \draw[outward,->] (3.53,1.09)--(4.30,1.09);
  \node[anchor=west] at (4.43,1.09) {Queried edges $e\in\mathcal Q_3$};
  \node[anchor=west] at (4.43,.60) {$\min_{x\in e}h(x)<3$};
  \draw[back] (3.53,-.18)--(4.30,-.18);
  \node[anchor=west] at (4.43,-.18) {Fresh edges $e\in\mathcal E_3$};
  \node[anchor=west] at (4.43,-.67) {$\min_{x\in e}h(x)=3$};
\end{tikzpicture}
\caption{Entry into $\Lambda_3$ for $\ell=(1,1,0)/\sqrt{2}$.
The walker follows the solid arrows from $0$ to $X_{\sigma_3}$.
The cross marks a failed attempt just before the last neutral jump.
The dashed edges lie in $\mathcal E_3$ and have not been queried by time $\sigma_3$}
\label{fig:fresh-layer}
\end{figure}

Let $\mathcal F_n^{\rm obs}$ be the history of attempt times, directions
and queried edge states through $\sigma_n$. This history is determined
by the attempt process and the edge processes with
$\min_{z\in e}h(z)<n$. By stationarity and independence, on
$\{\sigma_n<\infty\}$,
\[
\mathcal L\!\left(
 \bigl(\eta_{\sigma_n}(e+X_{\sigma_n})\bigr)_{e\in\mathcal E_0}
 \,\middle|\,\mathcal F_n^{\rm obs}
\right)
=\bigotimes_{e\in\mathcal E_0}\operatorname{Bernoulli}(p).
\]

\emph{Step 2. The killed generator and the mean holding time.}
We bound $\mathcal K_\varepsilon$ from below and use its inverse
to compute the mean holding time in a layer.
Identify $\mathcal E_n$ with $\mathcal E_0$ by translation at entry.
On $\{\sigma_n<\infty\}$, the strong Markov property at $\sigma_n$
gives independence of the future attempt and refresh increments
and their marks from the history through entry.
Together with the preceding conditional law,
this gives the same initial law and evolution in each new layer.
Write $\pi$ for the corresponding product law on $\mathcal E_n$. Let
$f:\{0,1\}^{\mathcal E_n}\to\mathbb R$ be a cylinder function and
$\mathcal K_\varepsilon$ the negative generator of the process killed
at $\sigma_{n+1}$. Write $\E_\eta^{(n)}$ for expectation from the entry
site $X_{\sigma_n}$ with initial layer configuration
$\eta\in\{0,1\}^{\mathcal E_n}$. Then
\[
\begin{aligned}
(\mathcal K_\varepsilon f)(\eta)
&=\lim_{t\downarrow0}
\frac{
 f(\eta)-\E_\eta^{(n)}\!\left[
 \mathbf 1_{\{\sigma_n+t<\sigma_{n+1}\}}\,
 f\!\left(
 \bigl(\eta_{\sigma_n+t}(e+X_{\sigma_n+t}-X_{\sigma_n})\bigr)_
 {e\in\mathcal E_n}
 \right)
 \right]
}{t}\\
&=(1-\varepsilon)
 \underbrace{\frac1k\sum_{u\in A}
 \eta(\{X_{\sigma_n},X_{\sigma_n}+u\})f(\eta)}_{(Bf)(\eta)}\\
&\quad-
 \underbrace{\mu\sum_{e\in\mathcal E_n}\sum_{b=0}^1
 p^b(1-p)^{1-b}
 \left[
 f\!\left(
 \bigl(\eta(e')+(b-\eta(e))\mathbf1_{\{e'=e\}}\bigr)_
 {e'\in\mathcal E_n}
 \right)-f(\eta)
 \right]}_{(L_{\rm ref}f)(\eta)}\\
&\quad-
 \varepsilon\underbrace{\frac1{2(d-k)}
 \sum_{\substack{u\in\U\\ \ell\cdot u=0}}
 \eta(\{X_{\sigma_n},X_{\sigma_n}+u\})
 \left[
 f\!\left((\eta(e+u))_{e\in\mathcal E_n}\right)-f(\eta)
 \right]}_{(L_{\rm neu}f)(\eta)}\\
&=(\mathcal K_0f)(\eta)+\varepsilon(Df)(\eta),
\qquad
\mathcal K_0=B-L_{\rm ref},\quad D=-B-L_{\rm neu}.
\end{aligned}
\]
Under $L_{\rm ref}$, each edge is independently resampled from
$\operatorname{Bernoulli}(p)$ at rate $\mu$. The operator $L_{\rm neu}$
describes rate-one attempts in uniformly chosen neutral directions.
A successful attempt in direction $u$ gives the configuration
$(\eta(e+u))_{e\in\mathcal E_n}$, and a failed attempt leaves it unchanged.

The product law $\pi$ is invariant under neutral translations:
\[
\eta\sim\pi,\quad u\in\U,\quad \ell\cdot u=0
\qquad\Longrightarrow\qquad
\bigl(\eta(e'+u)\bigr)_{e'\in\mathcal E_n}\sim\pi.
\]
Changing variables pairs each open neutral move with its reverse:
\[
\begin{aligned}
&\int f(\eta)\,\eta(\{X_{\sigma_n},X_{\sigma_n}+u\})\,
 f_2\!\left((\eta(e'+u))_{e'\in\mathcal E_n}\right)\,d\pi(\eta)\\
&\qquad =\int f\!\left((\eta(e'-u))_{e'\in\mathcal E_n}\right)\,
 \eta(\{X_{\sigma_n},X_{\sigma_n}-u\})\,f_2(\eta)\,d\pi(\eta).
\end{aligned}
\]
Summing over the neutral directions gives self-adjointness, and
Jensen's inequality gives the contraction bound:
\[
\begin{gathered}
\langle f,(I+L_{\rm neu})f_2\rangle_\pi
=\langle(I+L_{\rm neu})f,f_2\rangle_\pi,
\qquad (I+L_{\rm neu})\one=\one,\\
\|(I+L_{\rm neu})f\|_{L^2(\pi)}^2
\le\langle\one,(I+L_{\rm neu})(f^2)\rangle_\pi
=\langle(I+L_{\rm neu})\one,f^2\rangle_\pi
=\|f\|_{L^2(\pi)}^2,\\
0\le\langle f,-L_{\rm neu}f\rangle_\pi
=\|f\|_{L^2(\pi)}^2-\langle f,(I+L_{\rm neu})f\rangle_\pi
\le2\|f\|_{L^2(\pi)}^2
\qquad\Longrightarrow\qquad 0\le-L_{\rm neu}\le2I.
\end{gathered}
\]

A single forward edge gives a positive lower bound for $\mathcal K_0$.
Fix $e\in\bigl\{\{X_{\sigma_n},X_{\sigma_n}+u\}:u\in A\bigr\}$. Then
\[
\begin{gathered}
kB\ge\eta(e),\qquad
(L_ef)(\eta):=\mu\sum_{b=0}^1p^b(1-p)^{1-b}
\left[
f\!\left(
\bigl(\eta(e')+(b-\eta(e))\mathbf1_{\{e'=e\}}\bigr)_{e'\in\mathcal E_n}
\right)-f(\eta)
\right],\\
-L_{\rm ref}=\sum_{e'\in\mathcal E_n}(-L_{e'})\ge-L_e\ge0,\qquad
\eta(e)-L_e\cong
\begin{pmatrix}
\mu p & -\mu\sqrt{p(1-p)}\\
-\mu\sqrt{p(1-p)} & 1+\mu(1-p)
\end{pmatrix}\otimes I
\ge\frac{\mu p}{1+\mu}\,I.
\end{gathered}
\]
The one-bit matrix has trace $1+\mu$ and determinant $\mu p$.
Together with $-L_{\rm neu}\ge0$, these bounds give
\[
\mathcal K_\varepsilon
=(1-\varepsilon)\mathcal K_0+\varepsilon(-L_{\rm ref}-L_{\rm neu})
\ge(1-\varepsilon)\mathcal K_0
\ge\frac{1-\varepsilon}{k}\bigl(\eta(e)-L_e\bigr)
\ge\frac{(1-\varepsilon)\mu p}{k(1+\mu)}\,I,
\qquad 0\le\varepsilon<1.
\]

The product refresh generator is self-adjoint on $L^2(\pi)$.
Products of the centered bits over finite edge sets $F$, including
the empty product, form an orthogonal basis with eigenvalues
$-\mu|F|$. Thus cylinder functions form a core, also for the bounded
self-adjoint perturbation $\mathcal K_\varepsilon$ of $-L_{\rm ref}$,
and the lower bound extends to its domain.

To identify the killed semigroup $S_t$, put $R_t=e^{tL_{\rm ref}}$ and
$P_\varepsilon=(1-\varepsilon)(I-B)+\varepsilon(I+L_{\rm neu})$.
The latter is the one-attempt operator with zero payoff on a forward
exit. Conditioning on the first attempt gives
\[
 S_t=e^{-t}R_t+\int_0^t e^{-s}R_s P_\varepsilon S_{t-s}\,ds.
\]
Both $R_s$ and $P_\varepsilon$ are contractions on $L^2(\pi)$.
Conditioning on all attempt times gives a series whose term for
$j$ attempts has norm at most $e^{-t}t^j/j!$. It therefore defines
the killed operators on $L^2(\pi)$, and iteration gives uniqueness
among locally bounded solutions. Since
$L_{\rm ref}-I+P_\varepsilon=-\mathcal K_\varepsilon$,
differentiating $e^{-s}R_s e^{-(t-s)\mathcal K_\varepsilon}$ on
the common generator domain and integrating over $0\le s\le t$
shows that $e^{-t\mathcal K_\varepsilon}$ solves the same equation.
Hence, on $\{\sigma_n<\infty\}$,
\[
\Prob\!\left(
 \sigma_{n+1}-\sigma_n>t\mid\mathcal F_n^{\rm obs}
\right)
=\langle\one,e^{-t\mathcal K_\varepsilon}\one\rangle_\pi
\le\exp\!\left(-\frac{(1-\varepsilon)\mu p}{k(1+\mu)}\,t\right).
\]
Since $\sigma_0=0$, every $\sigma_n$ is finite almost surely. The
successive holding times are therefore i.i.d. with finite mean
$T_\varepsilon$. Each advance increases the projection by $a$, so
the renewal formula and integration of the killed semigroup give
\[
T_\varepsilon
=\int \E_\eta^{(n)}[\sigma_{n+1}-\sigma_n]\,d\pi(\eta)
=\int_0^\infty \langle\one,e^{-t\mathcal K_\varepsilon}\one\rangle_\pi\,dt
=\langle\one,\mathcal K_\varepsilon^{-1}\one\rangle_\pi,
\qquad U_{\rm n}(\varepsilon)=\frac{a}{T_\varepsilon}.
\]

\emph{Step 3. The second-order coefficient.}
We expand $T_\varepsilon$ at zero and show that
$[\varepsilon^2]U_{\rm n}(\varepsilon)<0$ when $\rho_k=0$.
At $\varepsilon=0$, the action of $\mathcal K_0$ on functions of the
forward count reduces to $\mathcal H$. Thus
\[
\begin{gathered}
g(\eta):=g\!\left(\sum_{u\in A}
 \eta(\{X_{\sigma_n},X_{\sigma_n}+u\})\right),\\
(\mathcal K_0g)(\eta)
=(\mathcal H g)\!\left(\sum_{u\in A}
 \eta(\{X_{\sigma_n},X_{\sigma_n}+u\})\right)
\overset{\eqref{eq:rho-k}}{=}1,
\qquad
\mathcal K_0^{-1}\one=g,
\qquad T_0=\langle\one,g\rangle_\pi=T.
\end{gathered}
\]
By linearity of the differential (Lemma~\ref{lem:analytic}), the
derivative for uniform neutral attempts is the average of the
single-direction derivatives following \eqref{eq:oriented-linear}:
\[
-\frac{aT'_0}{T^2}
=U_{\rm n}'(0)
=\frac{1}{2(d-k)}\sum_{\substack{u\in\U\\\ell\cdot u=0}}(-ap\rho_k)
=-ap\rho_k,
\qquad \rho_k=0\ \Longrightarrow\ T'_0=0.
\]

The bounds on $L_{\rm neu}$ and $\mathcal K_0$ give
\[
\|D\|\le\|B\|+\|L_{\rm neu}\|\le3,
\qquad
\|\mathcal K_0^{-1}\|\le\frac{k(1+\mu)}{\mu p}.
\]
The resolvent expansion therefore yields
\[
T_\varepsilon
=\langle\one,\mathcal K_0^{-1}(I+\varepsilon D\mathcal K_0^{-1})^{-1}\one\rangle_\pi
=T-\varepsilon\langle g,Dg\rangle_\pi
+\varepsilon^2\langle Dg,\mathcal K_0^{-1}Dg\rangle_\pi
+O(\varepsilon^3).
\]
Since $L_{\rm ref}\one=L_{\rm neu}\one=0$, we have
\[
D\one=-\mathcal K_0\one=-B,\qquad
\langle D\one,g\rangle_\pi
=-\langle\one,\mathcal K_0g\rangle_\pi=-1,\qquad
\langle\one,\mathcal K_0\one\rangle_\pi=\pi(B)=p.
\]
Cauchy--Schwarz gives
\[
|\langle D\one,g\rangle_\pi|^2
=|\langle\mathcal K_0^{1/2}\one,\mathcal K_0^{-1/2}Dg\rangle_\pi|^2
\le\langle\one,\mathcal K_0\one\rangle_\pi
   \langle Dg,\mathcal K_0^{-1}Dg\rangle_\pi.
\]
When $\rho_k=0$, the linear term vanishes, so expanding
$a/T_\varepsilon$ gives
\[
[\varepsilon^2]U_{\rm n}(\varepsilon)
=-\frac{a}{T^2}\langle Dg,\mathcal K_0^{-1}Dg\rangle_\pi
\le-\frac{a}{T^2}\frac{|\langle D\one,g\rangle_\pi|^2}
{\langle\one,\mathcal K_0\one\rangle_\pi}
=-\frac{a}{pT^2}<0.
\]
\end{proof}

\subsection{The effect of a single reverse attempt}
\begin{proposition}\label{prop:reverse-linear}
Let $U_{\rm r}(\varepsilon)$ be the projected speed under the attempt law
\[
q_\varepsilon(u)=\frac{1-\varepsilon}{k}\mathbf 1_A(u)+\frac{\varepsilon}{k}\mathbf 1_{-A}(u),\qquad u\in\U.
\]
Then $\rho_k\ge0\implies U_{\rm r}'(0)<0$.
\end{proposition}

\begin{proof}
\emph{Step 1. The response to an inserted attempt.}
We express the speed derivative in terms of the passage-time
changes caused by single insertions.
Use the finite-window model with radius $R=2$, corresponding
to $n=1$ in Proposition~\ref{prop:jets}.
Its state space is $\{?,0,1\}^{E_2}$.

For a direction $u\in\U$, let $s'_u$ denote the random window
state obtained from $s$ after an attempt in direction $u$,
including the recentering of the window upon a successful move.
Define the rate-one forward and reverse attempt generators
by their actions on a function $h$ on the window state space:
\[
 (Q_{\rm f}h)(s)
 =\frac1k\sum_{u\in A}\E[h(s'_u)-h(s)],
 \qquad
 (Q_{\rm r}h)(s)
 =\frac1k\sum_{u\in -A}\E[h(s'_u)-h(s)].
\]
Here the expectations are over the random outcome of the
attempt, given $s$ and $u$.

Let $Q_0$ be the generator of the forward-only window process,
including the record-erasure transitions of Definition~3.1.

The corresponding projected drifts are
\[
 \begin{aligned}
 j_{\rm f}(s)
 &=\frac{a}{k}\sum_{u\in A}
   \left(\one_{\{s(\{0,u\})=1\}}
         +p\one_{\{s(\{0,u\})=?\}}\right),\\
 j_{\rm r}(s)
 &=-\frac{a}{k}\sum_{u\in -A}
   \left(\one_{\{s(\{0,u\})=1\}}
         +p\one_{\{s(\{0,u\})=?\}}\right).
 \end{aligned}
\]
Taking the starting vertex to be the origin, put
\[
 H(x)=\frac{\ell\cdot x}{a},\qquad
 H(x+u)-H(x)=
 \begin{cases}
  1,&u\in A,\\
  -1,&u\in -A.
 \end{cases}
\]
Under forward-only attempts, let $\tau_j$ be the time of the
$j$th successful advance. By \eqref{eq:rho-k}, the mean holding
time at a fresh site is $T=\pi_k g$, where $g(j)=\E_j\tau_{\rm exit}$.
During a holding interval, one may fill in the unrecorded
forward edges at its start with independent Bernoulli$(p)$ states
and then refresh all forward edges as in the original walk.
By independence of the unrevealed marks this gives the query
law of Definition~\ref{def:finite-window} until the next advance.
The mean holding time for any such initial configuration is at most
$\|g\|_\infty$, so
\[
 f(s):=\E_s\tau_2\le 2\|g\|_\infty<\infty.
\]

Every initially recorded endpoint satisfies $H(x)\le\|x\|_1\le2$.
At the second advance the outgoing forward edges join heights
$2$ and $3$, so none was initially recorded or previously queried.
Thus
\[
 \E_s(\tau_3-\tau_2)=T,\qquad \E_s\tau_3=f(s)+T.
\]
Let $s'$ be the state after the first attempt or record erasure,
and let $I$ indicate a successful advance at that event. Put
\[
 r(s)=1+\mu\#\{e\in E_2:s(e)\ne ?\},\qquad
 \Prob_s(I=1)=\frac{j_{\rm f}(s)}{ar(s)}.
\]
Since $3-I$ advances remain, the first-event equation gives
\[
 \begin{aligned}
 f(s)+T&=\frac1{r(s)}+\E_s\bigl[f(s')+T(1-I)\bigr],\\
 1+(Q_0 f)(s)&=1+r(s)\E_s[f(s')-f(s)]=\frac{T}{a}j_{\rm f}(s),\\
 j_{\rm f}-v_0Q_0f&=v_0,\qquad v_0=\frac aT=U_{\rm r}(0).
 \end{aligned}
\]
The advance rate $j_{\rm f}/a$ includes advances preserving the window state.

Let $\pi_0$ denote the stationary distribution of the
forward-only window process.
To specify the joint observation law, start the forward walk
with empty records in the stationary environment and denote its
expectation by $\E_{\rm f}$. Let $S_t$ record the queried edges in
the radius-two window until their next refresh or removal.
For an observation $Z_s$ of the trajectory and environment relative
to the walker at time $s$, use the occupation law
\[
 \E_{\rm obs} Z
 =\frac1T\E_{\rm f}\int_0^\infty
   \one_{\{\tau_3>\tau_2+t\}} Z_{\tau_2+t}\,dt .
\]
This is a probability law since $\E_{\rm f}(\tau_3-\tau_2)=T$.
Below, unsubscripted expectations of observations use this law.

Under forward-only attempts, an edge can be queried again only
before leaving its departure site. Thus in the filtration of
attempts, query outcomes and record erasures as they occur, $S_t$
has generator $Q_0$ and the $\tau_j$ are stopping times.
At $\tau_j$ for $j\ge2$, only records from the last two holding
intervals can remain, since an earlier departure site has height
at most $j-3$ and is outside the window. For each interval, take
the attempts through departure, the outgoing edge states at entry
and all subsequent marked refreshes of these edges, with times
and positions relative to entry. These data are i.i.d. across
intervals by the fresh-site construction and independent increments,
since later forward intervals never use these edges.
Thus $S_{\tau_j}$ is the same function of the last two sets of
data for every $j\ge2$, so $S_{\tau_2}$ and $S_{\tau_3}$ have the same law.
For every window function $h$, Dynkin's formula at these integrable
stopping times gives
\[
 \E_{\rm obs}[(Q_0h)(S)]
 =T^{-1}\E_{\rm f}[h(S_{\tau_3})-h(S_{\tau_2})]=0.
\]
By uniqueness in Proposition~\ref{prop:window-stationary-velocity},
the observed window $S$ has law $\pi_0$.

The age $t$ in this integral has density
$T^{-1}\Prob_{\pi_k}(\tau_{\rm exit}>t)$.
Given this age, the preceding departure configuration and direction
have their ordinary joint law. They are independent of the current
forward edges and attempts up to age $t$, which have the law of
a fresh interval conditioned on survival to $t$. Indeed, the
indicator concerns only this last interval up to $t$ and imposes
no condition on subsequent Poisson increments or their marks.
At the observation time, insert one additional attempt with
an independent direction, uniform in $A$ or in $-A$, and
thereafter resume forward-only attempts.

For $i\in\{{\rm f},{\rm r}\}$, let $D_i$ and $D_0$ be the passage
times from the observation time to the level one unit above the
current height, with and without insertion of type $i$, respectively.
Put $\Delta_i=D_i-D_0$. Couple the two walks using the same edge
processes and future attempts. The geometric argument in the
proof of Proposition~\ref{prop:jets} applies to any finite prefix,
without a restriction to one regeneration cycle. With at most one
reverse attempt, an exit between two queries of the same edge
would give $4\le 2K+1\le3$, where $K$ counts nonforward attempts
in the prefix. Thus every unrecorded edge about to be queried is
either previously unqueried or refreshed since its last query.
Given each walk's own history of attempts, outcomes and erasures
before that query, the state of this edge has law
$\operatorname{Bernoulli}(p)$, and the retained records have
independent exponential residual lifetimes of rate $\mu$.
This holds at each fixed age $t$ on survival to $t$, hence also
under the observation law. The window therefore gives the same
passage times as the lattice walk.

Fix $i$ and write $\sigma$ and $s'$ for the height increment and
window state after insertion. Without insertion, the next advance
reaches a fresh site, so $\E[D_0\mid s]=f(s)-T$. After insertion,
$1-\sigma$ advances remain. If $\sigma=0$, the next advance still
reaches a fresh site. If $\sigma=1$, the target has been reached
and the next two holding times start at fresh sites, so $f(s')=2T$.
Thus
\[
 \E[D_i\mid s,s',\sigma]
 =\begin{cases}
 f(s'),&\sigma=-1,\\
 f(s')-T,&\sigma=0,\\
 0,&\sigma=1
 \end{cases}
 =f(s')-T(1+\sigma).
\]
Taking expectations gives
\[
 \E\Delta_i=\E\bigl[f(s')-f(s)-T\sigma\bigr],\qquad i\in\{{\rm f},{\rm r}\}.
\]

Under the perturbed attempt law, the window generator and
its projected drift are, respectively,
\[
 \begin{aligned}
 Q_\varepsilon
 &=Q_0+\varepsilon(Q_{\rm r}-Q_{\rm f}),\\
 j_\varepsilon
 &=j_{\rm f}+\varepsilon(j_{\rm r}-j_{\rm f}).
 \end{aligned}
\]
Let $\pi_\varepsilon$ be the stationary distribution of $Q_\varepsilon$,
writing $\pi_\varepsilon h=\sum_s\pi_\varepsilon(s)h(s)$ here.
The projected window speed is $\pi_\varepsilon j_\varepsilon$.
For $0\le\varepsilon<1$ and $u\in\U\setminus A$, the relative weights are
\[
 z_u=\frac{\varepsilon}{1-\varepsilon}\mathbf 1_{-A}(u).
\]
Propositions~\ref{prop:window-taylor-recursion} and~\ref{prop:jets} give
\[
 \pi_\varepsilon\longrightarrow\pi_0\quad(\varepsilon\downarrow0),
 \qquad U_{\rm r}'(0)=
 \left.\frac{d}{d\varepsilon}(\pi_\varepsilon j_\varepsilon)\right|_{\varepsilon=0}.
\]

By stationarity, $\pi_\varepsilon Q_\varepsilon f=0$.
Using the first-event identity, we therefore obtain
\[
\begin{aligned}
 \pi_\varepsilon j_\varepsilon
 &=\pi_\varepsilon
   (j_\varepsilon-v_0Q_\varepsilon f)\\
 &=\pi_\varepsilon(j_{\rm f}-v_0Q_0f)
   +\varepsilon\pi_\varepsilon
   \bigl(j_{\rm r}-j_{\rm f}
          -v_0(Q_{\rm r}-Q_{\rm f})f\bigr)\\
 &=v_0+\varepsilon\pi_\varepsilon
   \bigl(j_{\rm r}-j_{\rm f}
          -v_0(Q_{\rm r}-Q_{\rm f})f\bigr).
\end{aligned}
\]

On the other hand, the mean passage-time changes derived
above satisfy
\[
 \E\Delta_{\rm f}
 =\pi_0(Q_{\rm f}f)-\frac{T}{a}\pi_0j_{\rm f},
 \qquad
 \E\Delta_{\rm r}
 =\pi_0(Q_{\rm r}f)-\frac{T}{a}\pi_0j_{\rm r}.
\]
Taking the derivative at zero in the stationary drift
identity and using $v_0=a/T$ yields
\begin{equation}\label{eq:reverse-corrector}
 U_{\rm r}'(0)
 =\pi_0\bigl(j_{\rm r}-j_{\rm f}
             -v_0(Q_{\rm r}-Q_{\rm f})f\bigr)
 =-v_0\E(\Delta_{\rm r}-\Delta_{\rm f}).
\end{equation}

\emph{Step 2. The occupation and departure laws.}
We compute the forward-insertion term and obtain the laws
needed to estimate the reverse-insertion term.
Index the directions in $A$ by $1,\ldots,k$. Let $\eta_i$ be the
state of the $i$th forward edge at the current site. Put
\[
 \eta=(\eta_1,\ldots,\eta_k),\qquad J=\sum_{i=1}^k\eta_i,\qquad
 \boldsymbol\pi=\operatorname{Bernoulli}(p)^{\otimes k}.
\]
At a fresh site $\eta\sim\boldsymbol\pi$ and $J\sim\pi_k$.
We write $\E$ for expectation under the stationary occupation law,
$\langle\cdot,\cdot\rangle$ for the inner product under $\pi_k$, and
\[
 B(\eta)=J/k,\qquad g(\eta)=g(J),\qquad
 (e^{-t\mathcal H}\one)(\eta)=(e^{-t\mathcal H}\one)(J).
\]
For any bit function $F$, the renewal
occupation formula and reversibility of the killed bit semigroup give
\[
 \E F(\eta)
 =T^{-1}\int_0^\infty
   \boldsymbol\pi\!\left[F\,(e^{-t\mathcal H}\one)\right]dt
 =T^{-1}\boldsymbol\pi(Fg).
\]
Indeed, the full bit generator is the sum of the reversible
single-edge refresh generators. Subtracting the real multiplication
operator $B$ preserves self-adjointness in $L^2(\boldsymbol\pi)$.
The resulting killed generator restricts to $-\mathcal H$ on
functions of $J$, so its semigroup applied to $\one$ gives
$e^{-t\mathcal H}\one$ even when $F$ is not a function of $J$.
A failed forward insertion leaves the coupled path unchanged.
A successful one removes the residual holding time, of conditional
mean $g(\eta)$. Given $\eta$, success has probability $B(\eta)$
and is independent of the residual holding time without insertion.
Hence
\[
 \E[\Delta_{\rm f}\mid\eta]=-B(\eta)g(\eta).
\]
Taking expectations and using \eqref{eq:reverse-corrector} give
\begin{equation}\label{eq:reverse-forward-term}
 \E\Delta_{\rm f}=-\E[B(\eta)g(\eta)]
 =-\frac{\langle g,Bg\rangle}{T},\qquad
 U_{\rm r}'(0)=-v_0
 \left(\E\Delta_{\rm r}+\frac{\langle g,Bg\rangle}{T}\right).
\end{equation}

Let $\nu_i$ denote the conditional law of $\eta$ immediately
before a successful forward jump in direction $i$. Weighting the
occupation law by the jump rate $\eta_i/k$ gives
\begin{equation}\label{eq:reverse-predecessor}
 d\nu_i(\eta)=\eta_i g(\eta)\,d\boldsymbol\pi(\eta),\qquad
 \boldsymbol\pi(\eta_i g)=\pi_k(Bg)
 =\langle\mathcal H\one,g\rangle=1 .
\end{equation}
The current holding time starts with fresh forward edges independent
of the departure configuration. Let $\mathcal A$ be the time since
the last successful forward jump at the stationary observation time.
Given $\mathcal A=t$, the edge to the predecessor was open $t$ time
units ago and the other $k-1$ reverse edges are unqueried. Thus the
conditional probability of a successful reverse attempt is
\begin{equation}\label{eq:reverse-accept}
 r_t=\frac{p+(1-p)e^{-\mu t}}{k}+\frac{k-1}{k}p
     =p+\frac{1-p}{k}e^{-\mu t}.
\end{equation}

Let $\eta(t)$ be the forward edge configuration at time $t$ at a
site entered at time zero with fresh edges. The $k$ edge processes and
their rate-$1/k$ attempt clocks are independent. Survival to time
$t$ requires that no direction has had a successful attempt, so
\[
 \mathcal L_{\boldsymbol\pi}(\eta(t)\mid\tau_{\rm exit}>t)
 =\operatorname{Bernoulli}(p_t)^{\otimes k},\qquad
 p_t=\Prob_{\boldsymbol\pi}(\eta_i(t)=1\mid\tau_{\rm exit}>t).
\]
For one edge, refresh changes the open probability at rate
$\mu(p-p_t)$ and killing removes open mass at rate $p_t/k$. Hence
\[
 p_{t+h}=\frac{p_t+\{\mu(p-p_t)-p_t/k\}h+o(h)}{1-p_t h/k+o(h)},
 \qquad h\downarrow0.
\]
It follows that
\[
 p_0=p,\qquad p_t'=\mu(p-p_t)-\frac1k p_t(1-p_t).
\]
Since $p'_0<0$, uniqueness for this autonomous equation implies
that $p_t$ is nonincreasing. Coupling the refreshes and attempts
preserves the order of the initial configurations up to the first
success, so $g$ is nonincreasing in each coordinate. Thus the mean
residual holding time $G_t$ given $\mathcal A=t$ satisfies
\[
 G_t=\E_{\operatorname{Bin}(k,p_t)}g,\qquad
 s\le t\ \Longrightarrow\ G_s\le G_t,\qquad
 \E G_{\mathcal A}=\E g(\eta)=\frac{\langle g,g\rangle}{T}.
\]

\emph{Step 3. The delay after a successful reversal.}
We show that the mean passage-time change under a reverse
insertion is nonnegative when $\rho_k\ge0$.
Figure~\ref{fig:reverse-advance} shows the possible reversals and
subsequent advances for $A=\{e_1,e_2\}$.

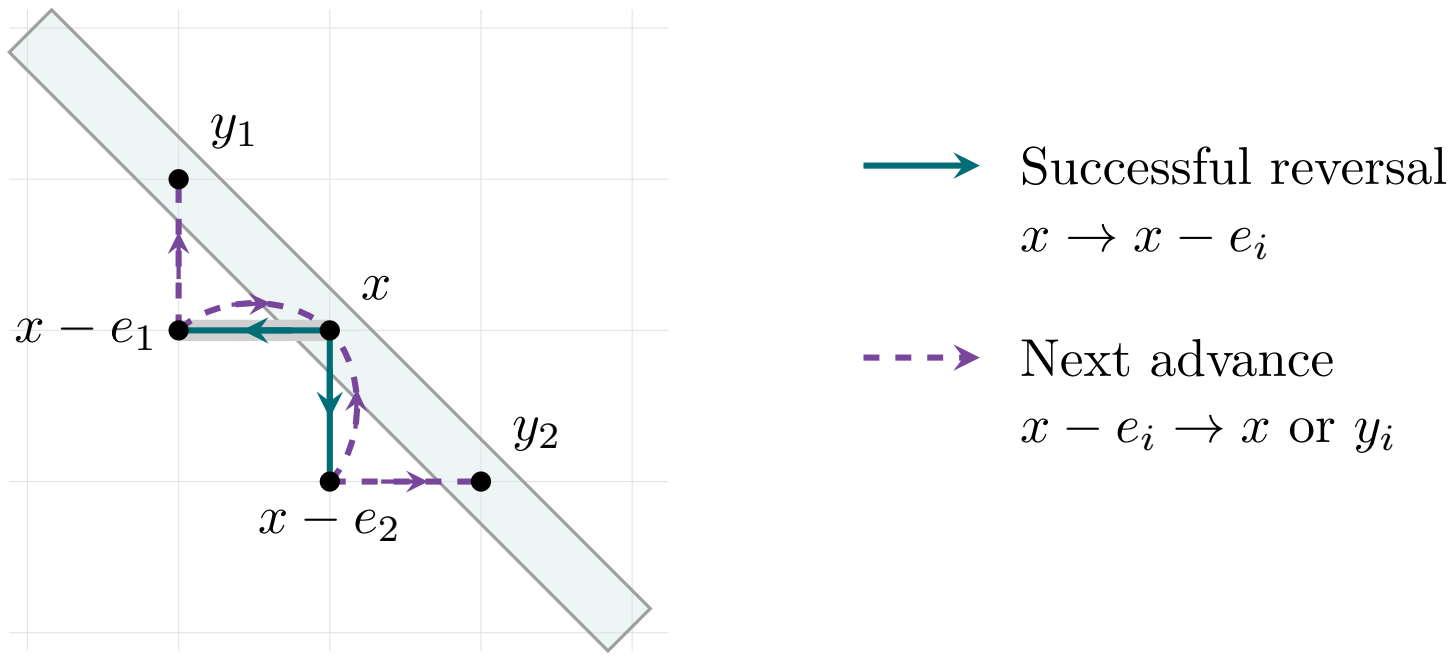
\begin{figure}[htbp]
\centering
\definecolor{windowteal}{HTML}{006D77}
\definecolor{windowpurple}{HTML}{78469B}
\begin{tikzpicture}[
  x=1cm,y=1cm,font=\small,>=stealth,
  outward/.style={draw=windowteal,line width=1.15pt},
  back/.style={draw=windowpurple,line width=1.15pt,dashed}
]
  \coordinate (X) at (0,0);
  \coordinate (P) at (-1,0);
  \coordinate (Q) at (0,-1);
  \coordinate (Y) at (-1,1);
  \coordinate (Z) at (1,-1);

  \fill[windowteal!7]
    (-2.12,1.84)--(1.84,-2.12)--(2.12,-1.84)--(-1.84,2.12)--cycle;
  \foreach \k in {-2,-1,0,1,2}{
    \draw[gray!23,very thin] (\k,-2.12)--(\k,2.12);
    \draw[gray!23,very thin] (-2.12,\k)--(2.24,\k);
  }
  \draw[gray!75,line width=.6pt]
    (-2.12,1.84)--(1.84,-2.12)--(2.12,-1.84)--(-1.84,2.12)--cycle;

  \draw[gray!37,line width=4pt] (P)--(X);
  \draw[outward] (P)--(X)--(Q);
  \draw[outward,->] (-.25,0)--(-.58,0);
  \draw[outward,->] (0,-.25)--(0,-.58);

  \draw[back] (P)--(Y) (Q)--(Z);
  \draw[draw=windowpurple,->,thick] (-1,.34)--(-1,.65);
  \draw[draw=windowpurple,->,thick] (.34,-1)--(.65,-1);
  \draw[back] (P) .. controls (-.75,.24) and (-.25,.24) .. (X);
  \draw[back] (Q) .. controls (.24,-.75) and (.24,-.25) .. (X);
  \draw[draw=windowpurple,->,thick] (-.65,.17)--(-.39,.18);
  \draw[draw=windowpurple,->,thick] (.17,-.65)--(.18,-.39);

  \foreach \V in {X,P,Q,Y,Z}
    \fill (\V) circle[radius=1.9pt];
  \node[above right,xshift=2pt,yshift=2pt] at (X) {$x$};
  \node[left] at (P) {$x-e_1$};
  \node[below] at (Q) {$x-e_2$};
  \node[above right,xshift=2pt,yshift=2pt] at (Y) {$y_1$};
  \node[above right,xshift=2pt,yshift=2pt] at (Z) {$y_2$};

  \draw[outward,->] (3.53,1.09)--(4.30,1.09);
  \node[anchor=west] at (4.43,1.09) {Successful reversal};
  \node[anchor=west] at (4.43,.60) {$x\to x-e_i$};
  \draw[back,->] (3.53,-.18)--(4.30,-.18);
  \node[anchor=west] at (4.43,-.18) {Next advance};
  \node[anchor=west] at (4.43,-.67) {$x-e_i\to x$ or $y_i$};
\end{tikzpicture}
\caption{A single reverse attempt at $x$ for $A=\{e_1,e_2\}$.
The walker arrived from $x-e_1$ along the edge highlighted in gray.
A successful reversal takes it to the predecessor $x-e_1$ or the
unvisited vertex $x-e_2$. From $x-e_i$ the next advance returns to
$x$ or reaches a fresh site $y_i$ on the shaded diagonal of height $H(x)$}
\label{fig:reverse-advance}
\end{figure}

Let $i$ be the direction of the open connecting edge viewed from
the lower vertex. On the remaining $k-1$ edges put
\[
 \bar\pi=\operatorname{Bernoulli}(p)^{\otimes(k-1)},\qquad
 g_i((\eta_j)_{j\ne i})=g\left(1+\sum_{j\ne i}\eta_j\right).
\]
Let $P_t$ be their refresh semigroup without killing. At an unvisited
lower vertex, \eqref{eq:reverse-predecessor} gives the mean holding time
\[
 \bar\pi g_i=\frac{\boldsymbol\pi(\eta_i g)}p=\frac1p.
\]
At the predecessor, the departure law of the remaining edges has
density $pg_i$ with respect to $\bar\pi$ by \eqref{eq:reverse-predecessor}.
Given $\mathcal A=t$, these edges refresh independently of the
connecting edge. By reversibility, the mean holding time is
\[
 p\langle g_i,P_tg_i\rangle_{\bar\pi}
 =p\|P_{t/2}g_i\|_{L^2(\bar\pi)}^2
 \ge p(\bar\pi g_i)^2=\frac1p.
\]
Given the age and the direction of the last forward jump, the
reverse attempt and the time and destination of the first subsequent
advance on success depend only on the independent inserted
direction, the lower edges and subsequent attempts.
They are independent of the original forward edges and their refreshes.
At that advance the future attempt increments are fresh by
the strong Markov property.
If this advance reaches a fresh site, the mean holding time there is
$T$. If it returns to the original site after time $w$, the forward
edges have independent Bernoulli states with parameter $p_{t,w}$, where
\[
 p_{t,w}=p+(p_t-p)e^{-\mu w}\le p,\qquad
 \E_{\operatorname{Bin}(k,p_{t,w})}g\ge\pi_k g=T.
\]
The original mean residual holding time given $\mathcal A=t$ and
reverse success is $G_t$. On failure the coupled paths agree. Hence
\[
 \E[\Delta_{\rm r}\mid\mathcal A=t]\ge r_t(p^{-1}+T-G_t).
\]
Since $r_t$ is nonincreasing and $G_t$ is nondecreasing,
$\operatorname{Cov}(r_{\mathcal A},G_{\mathcal A})\le0$.
Using \eqref{eq:rho-k} and $T=\langle g,\mathcal H g\rangle$ gives
\[
\begin{aligned}
 \E\Delta_{\rm r}
 &\ge\E\!\left[r_{\mathcal A}(p^{-1}+T-G_{\mathcal A})\right]
 \ge (\E r_{\mathcal A})
        \left(p^{-1}+T-\frac{\langle g,g\rangle}{T}\right)\\
 &=\frac{\E r_{\mathcal A}}{pT}
   \left(\langle g,-L_kg\rangle+pT^2\rho_k\right)\ge0
 \qquad(\rho_k\ge0).
\end{aligned}
\]
As $g>0$ and $\pi_k(B)=p>0$, \eqref{eq:reverse-forward-term}
gives $U_{\rm r}'(0)<0$.
\end{proof}

\subsection{Classification for equal magnitudes and a uniform Taylor order}
\begin{corollary}\label{cor:equal-criterion}
Suppose $|\ell_i|\in\{0,a\}$ for every $i$, where $a>0$, and let
$k=\#\{i:|\ell_i|=a\}$. Then, for all sufficiently large $\lambda$,
\[
 \operatorname{sgn}v_\ell'(\lambda)=
 \begin{cases}
  +1, & \rho_k\ge0,\\
  -1, & k<d \text{ and } \rho_k<0,\\
  -\operatorname{sgn}C_{\beta_0}, & k=d \text{ and } \rho_k<0,
 \end{cases}
\]
where $C_{\beta_0}$ is the first nonzero grouped coefficient
in Theorem~\ref{thm:main}.
\end{corollary}

\begin{proof}
Put $z=e^{-a\lambda}$. For $k<d$, set $c=2(d-k)/k$.
By Section~\ref{sec:neutral},
\[
 v_\ell(\lambda)=\frac aT-cap\rho_k z+O(z^2).
\]
If $\rho_k\ne0$, Theorem~\ref{thm:main} gives
$\operatorname{sgn}v_\ell'(\lambda)=\operatorname{sgn}\rho_k$
for all sufficiently large $\lambda$.

Suppose $k<d$ and $\rho_k=0$. The neutral and reverse weights are
$z$ and $z^2$, respectively. Setting the other class of weights
to zero gives the respective total attempt probabilities
\[
 \varepsilon_{\rm n}=\frac{2(d-k)z}{k+2(d-k)z}=\frac{cz}{1+cz},\qquad
 \varepsilon_{\rm r}=\frac{kz^2}{k+kz^2}=\frac{z^2}{1+z^2}.
\]
Each mixed monomial is $O(z^3)$. Since
$U_{\rm n}(0)=U_{\rm r}(0)=a/T$ and $U_{\rm n}'(0)=-ap\rho_k=0$,
Lemma~\ref{lem:analytic} gives
\[
 \begin{aligned}
 v_\ell(\lambda)
 &=U_{\rm n}(\varepsilon_{\rm n})+U_{\rm r}(\varepsilon_{\rm r})-\frac aT+O(z^3)\\
 &=\frac aT+\left(c^2[\varepsilon^2]U_{\rm n}(\varepsilon)
                      +U_{\rm r}'(0)\right)z^2+O(z^3).
 \end{aligned}
\]
By Propositions~\ref{prop:neutral-quadratic} and~\ref{prop:reverse-linear},
\[
 C_{\rm n}=c^2[\varepsilon^2]U_{\rm n}(\varepsilon)<0,\qquad
 C_{\rm r}=U_{\rm r}'(0)<0.
\]
For $k=d$, there are no neutral directions and
\[
 v_\ell(\lambda)=U_{\rm r}\!\left(\frac{z^2}{1+z^2}\right)
 =\frac aT+U_{\rm r}'(0)z^2+O(z^4).
\]
If $\rho_k\ge0$, Proposition~\ref{prop:reverse-linear} gives
$U_{\rm r}'(0)<0$. Theorem~\ref{thm:main} now gives eventual strict
increase in both quadratic cases and the asserted sign when
$k=d$ and $\rho_k<0$.
\end{proof}

For $k=1<d$, this recovers the axial classification, including
the eventual strict positivity of the derivative on the critical
curve proved by Olzhabayev and Schmid
\cite[proof of Theorem~1.4]{OS}.

\begin{corollary}\label{cor:diagonal-slow}
Suppose $k=d\ge2$ and fix $p\in(0,1)$. For all sufficiently small $\mu>0$, the projected speed satisfies $v_\ell'(\lambda)<0$ for all sufficiently large $\lambda$.
\end{corollary}

\begin{proof}
Write $g_0=g(0)$. By Remark~\ref{rem:refresh-limits}, as $\mu\downarrow0$,
\[
 g_0\longrightarrow\infty,\qquad
 \max_{1\le j\le k}g(j)\le\frac{k}{p},\qquad
 T=\pi_k(0)g_0+O(1).
\]
Let $J$ be the number of open forward edges at a stationary observation
time of the forward walk. By the occupation formula in the proof of
Proposition~\ref{prop:reverse-linear},
\[
 \Prob(J=j)=\frac{\pi_k(j)g(j)}{T},\qquad 0\le j\le k.
\]
Since $g(j)\le g_0$ by monotonicity,
\[
 \begin{aligned}
 g_0-T&\sim(1-\pi_k(0))g_0\longrightarrow\infty,\\
 0\le g_0-\E g(J)
 &=\frac1T\sum_{j=1}^k\pi_k(j)g(j)\bigl(g_0-g(j)\bigr)
 =O(g_0/T)=O(1).
 \end{aligned}
\]

Insert one reverse attempt and let $I$ indicate success. Write
$D_0$ for the original residual holding time and, on $\{I=1\}$,
$W_1,W_2$ for the two successive holding times after reversal.
Then
\[
 \E[D_0\mid\eta,I]=g(J),\qquad
 \Delta_{\rm r}=\begin{cases}
 0,&I=0,\\
 W_1+W_2-D_0,&I=1.
 \end{cases}
\]
Indeed, $D_0$ depends only on the current forward configuration $\eta$
and future clocks and marks. On success the connecting edge is open,
so $\E[W_1\mid I=1]\le k/p$.

Let $D$ be the event that the reverse attempt succeeds at a vertex
other than the predecessor and the first forward attempt there
succeeds along a different edge. The two edges are distinct and
fresh, so $\Prob(D)=((k-1)p/k)^2>0$. On $D$ the advance reaches
an unvisited vertex at the original height with fresh forward edges.
Thus
\[
 \E[W_2\mid D]=T,\qquad
 \E[W_2\mid I=1,D^c]\le g_0.
\]
Since $\langle g,Bg\rangle\le\langle g,\mathcal H g\rangle=T$,
\eqref{eq:reverse-forward-term} gives
\[
\begin{aligned}
 -\frac{T}{a}U_{\rm r}'(0)
 &=\E\Delta_{\rm r}+\frac{\langle g,Bg\rangle}{T}
 \le 1+\frac{k}{p}+\E[I(g_0-g(J))]-\Prob(D)(g_0-T)\\
 &\le 1+\frac{k}{p}+g_0-\E g(J)-\Prob(D)(g_0-T)
 \xrightarrow[\mu\downarrow0]{}-\infty .
\end{aligned}
\]
For $k=d$, the identity in the proof of Corollary~\ref{cor:equal-criterion}
therefore gives $[z^2]v_\ell=U_{\rm r}'(0)>0$ for sufficiently small
$\mu$, where $z=e^{-a\lambda}$. Theorem~\ref{thm:main} gives the claim.
\end{proof}

\begin{corollary}\label{cor:joint}
Let $d\ge2$, $\|\ell\|_2=1$, $\mu>0$, and $0<p<1$. Write
\[
 a=\max_{1\le i\le d}|\ell_i|,
 \qquad
 k=\#\{i:|\ell_i|=a\}.
\]
If $k<d$, let $b=\max_{i:\,|\ell_i|<a}|\ell_i|$ and let
$\rho_k(\mu,p)$ be given by \eqref{eq:rho-k}. Then, for all
sufficiently large $\lambda$,
\[
v_\ell'(\lambda)>0\quad\Longleftrightarrow\quad a\rho_k(\mu,p)\ge b,\qquad v_\ell'(\lambda)<0\quad\Longleftrightarrow\quad a\rho_k(\mu,p)<b.
\]

Let $\Omega_d=\{(\ell,\mu,p):\|\ell\|_2=1,\ \mu>0,\ 0<p<1\}$.
For each $d\ge2$, there exists $n_d\in\mathbb N$ such that, for every
$(\ell,\mu,p)\in\Omega_d$, the stopping stage of the projected-speed
test in Theorem~\ref{thm:main} satisfies
\[
 \left\lceil\frac{\beta_0}{\delta_*}\right\rceil\le n_d,
 \qquad
 k<d\ \Longrightarrow\
 \left\lceil\frac{\beta_0}{\delta_*}\right\rceil\le2.
\]
Moreover, for each $\sigma\in\{+1,-1\}$, the set
$\{(\ell,\mu,p)\in\Omega_d:\exists\,\lambda_0>0\ \forall\,\lambda\ge\lambda_0,\
\sigma v_\ell'(\lambda)>0\}$ is semialgebraic in $(\ell,\mu,p)$.
\end{corollary}

\begin{proof}
Suppose $k<d$. For $b>0$ apply Theorem~\ref{thm:oriented}, and for
$b=0$ apply Corollary~\ref{cor:equal-criterion}. Their proofs give
the asserted signs and
\[
 \delta_*=a-b,\qquad \beta_0\le 2(a-b),\qquad
 n_0=\left\lceil\frac{\beta_0}{\delta_*}\right\rceil\le2.
\]

Each weak ordering of the $2d$ projections $\ell\cdot u$ defines
a stratum of the unit sphere by linear equalities and inequalities.
On each such stratum $k$ is constant, and for $k<d$ both $a$ and $b$
are linear in $\ell$. By Cramer's rule in \eqref{eq:rho-k},
$\rho_k$ is rational in $(\mu,p)$ with no poles on the parameter
domain, since $\det\mathcal H\ne0$ and $T>0$. Thus $a\rho_k\ge b$
and $a\rho_k<b$ give semialgebraic regions on these finitely many
strata.

For $k=d$, put $\ell_*=(1,\ldots,1)/\sqrt d$ and
$\mathcal D_d=\{-1/\sqrt d,1/\sqrt d\}^d$. Coordinate reflections
preserve the projected speed and the grouped coefficients, so for
all $\ell\in\mathcal D_d$,
\[
 v_\ell(\lambda)=v_{\ell_*}(\lambda),\qquad
 \delta_u=\delta_*=\frac{2}{\sqrt d}\quad(u\in\U\setminus A),\qquad
 \nu\cdot\delta=|\nu|\delta_*.
\]
Thus stage $j$ tests the single exponent $j\delta_*$. Let $L$ be the
number of polynomials constructed in the proof of
Corollary~\ref{cor:semialg} for $\ell_*$, in increasing exponent order.
Combining the two cases gives
\[
 n_0\le\begin{cases}2,&k<d,\\L,&k=d,\end{cases}
 \qquad n_d:=\max\{2,L\}.
\]
For each $\sigma\in\{-1,1\}$, let $S_\sigma$ be the semialgebraic
region in Corollary~\ref{cor:semialg} for $\ell_*$. The corresponding
region for $k=d$ is $\mathcal D_d\times S_\sigma$. Its union with
the finitely many regions for $k<d$ is semialgebraic.
\end{proof}

\begin{remark}
Fix $d\ge2$, $p\in(0,1)$ and
$\ell=(1,\ldots,1)/\sqrt d$. With $x=e^{-2\lambda/\sqrt d}$,
write
\[
\begin{aligned}
 v_\ell(\lambda)
 &=U_{\rm r}\!\left(\frac{x}{1+x}\right)\\
 &=v_\ell(\infty)+c_1(\mu)x+c_2(\mu)x^2+O(x^3)
 \qquad(x\downarrow0).
\end{aligned}
\]
By Propositions~\ref{prop:window-taylor-recursion}
and~\ref{prop:jets}, $c_1$ and $c_2$ are rational functions
of $\mu$ with no poles on $(0,\infty)$.
By Corollary~\ref{cor:diagonal-slow} and its proof,
$c_1(\mu)=U_{\rm r}'(0)>0$ for all sufficiently small $\mu>0$.
By Remark~\ref{rem:refresh-limits} and Proposition~\ref{prop:reverse-linear},
\[
 \lim_{\mu\to\infty}\rho_d(\mu,p)=1
 \quad\Longrightarrow\quad
 c_1(\mu)=U_{\rm r}'(0)<0\quad\text{for all sufficiently large }\mu.
\]
Continuity and rationality therefore give
\[
 0<\#\{\mu>0:c_1(\mu)=0\}<\infty.
\]
At each such zero,
\[
 n_0\ge2,\qquad
 n_0=2\quad\Longleftrightarrow\quad c_2(\mu)\ne0.
\]

Does $c_1$ have a unique positive zero?
Is $c_2$ nonzero at every positive zero of $c_1$?
By Corollary~\ref{cor:joint}, an affirmative answer to the
second question for all $d$ and $p$ would give the sharp
uniform bound
\[
 \sup_{(\ell,\mu,p)\in\Omega_d}n_0=2,
 \qquad d\ge2,
\]
for the test in Theorem~\ref{thm:main}.
\end{remark}

\begin{appendices}
\section{An explicit upper bound on the number of stages}
\label{sec:cutoff}

Proposition~\ref{prop:explicit-cutoff} gives an explicit upper
bound $\beta_0\le E_*(d,\ell,\mu,p)$, so the test in
Theorem~\ref{thm:main} stops by stage
$\lceil E_*/\delta_*\rceil$. The proof uses an exponential
moment bound for the number $N$ of attempts in a regeneration
cycle and the identity
\[
 v_\ell(\infty)-v_\ell(0)=\frac{a}{T}.
\]

\begin{lemma}\label{lem:explicit-moments}
Let $\tau$ be the first regeneration time and $N$ the number
of attempts in $(0,\tau]$. Set
\begin{equation}\label{eq:cutoff-moment-constants}
 c=e^{-1/\mu},\qquad
 \theta=\min\left\{
   \frac14,\frac{\mu}{4},\frac{c\mu}{8(1-c)}
 \right\},\qquad
 b_0=\frac12\log(1+\theta).
\end{equation}
Then $\E[\tau]=c^{-1}=e^{1/\mu}$ and
\begin{equation}\label{eq:cutoff-moment-bounds}
 \E\!\left[e^{\theta\tau}\right]
 \le 1+\frac{4\theta}{c},
 \qquad
 \E\!\left[e^{b_0N}\right]
 \le \sqrt{1+\frac{4\theta}{c}}.
\end{equation}
\end{lemma}

\begin{proof}
The live-copy count $(C_t)_{t\ge0}$ is the queue-length process
of an initially empty $M/M/\infty$ queue with arrival rate $1$
and service rate $\mu$ per customer. Write
\[
 \tau=I+B,\qquad I=t_1\sim\operatorname{Exp}(1),
 \qquad I\perp\!\!\!\perp B,
\]
where $B$ is the first busy period. Stadje's formula
\cite{Stadje1985}, in the form given in
\cite[p.~400, Eqs.~(5.2)--(5.4)]{AW1999}, yields
\[
 \Prob(B>t)=\sum_{j\ge1}k_0^{*j}(t),\qquad t\ge0,
\]
where
\[
\begin{aligned}
 k_0(t)
 &=e^{-\mu t}\exp\!\left(-\int_0^t e^{-\mu u}\,du\right)\\
 &=c e^{-\mu t}\exp\!\left(\frac{e^{-\mu t}}{\mu}\right)\\
 &=-\frac{d}{dt}
   \left[c\exp\!\left(\frac{e^{-\mu t}}{\mu}\right)\right].
\end{aligned}
\]
For $s<\mu$, set
\[
 K_s=\int_0^\infty e^{st}k_0(t)\,dt,
 \qquad K_0=1-c.
\]
Since
\[
 e^{\theta t}k_0(t)
 =c e^{-(\mu-\theta)t}
   \exp\!\left(\frac{e^{-\mu t}}{\mu}\right)
 \le k_0\bigl((1-\theta/\mu)t\bigr),
 \qquad t\ge0,
\]
integration and \eqref{eq:cutoff-moment-constants} give,
for $s\le\theta$,
\[
\begin{aligned}
 K_s
 &\le K_\theta
 \le\frac{\mu K_0}{\mu-\theta}\\
 &=1-c+\frac{\theta(1-c)}{\mu-\theta}\\
 &\le 1-c+\frac{4\theta(1-c)}{3\mu}
 \le 1-\frac{5c}{6}<1.
\end{aligned}
\]

For $s\le\theta$, the independence of $I$ and $B$,
Tonelli's theorem and $K_s<1$ give
\begin{equation}\label{eq:cutoff-laplace}
\begin{aligned}
 \E[e^{s\tau}]
 &=\frac{\E[e^{sB}]}{1-s}\\
 &=\frac{1+s\int_0^\infty e^{st}\Prob(B>t)\,dt}{1-s}\\
 &=\frac{1+s\sum_{j\ge1}K_s^j}{1-s}\\
 &=1+\frac{s}{(1-s)(1-K_s)}.
\end{aligned}
\end{equation}
Differentiating \eqref{eq:cutoff-laplace} at $s=0$ and
evaluating it at $s=\theta$ give
\[
\begin{aligned}
 \E[\tau]
 &=\frac{1}{1-K_0}=c^{-1},\\
 \E[e^{\theta\tau}]
 &=1+\frac{\theta}{(1-\theta)(1-K_\theta)}\\
 &\le 1+\frac{\theta}{(3/4)(5c/6)}
 =1+\frac{8\theta}{5c}
 \le 1+\frac{4\theta}{c}.
\end{aligned}
\]

Let $N_t=\sum_{i\ge1}\one_{\{t_i\le t\}}$. With respect to
the marked Poisson filtration used in the proof of
Proposition~\ref{prop:copy-regeneration-speed}, $\tau$ is a
stopping time and $(e^{2b_0N_t-\theta t})_{t\ge0}$ is a
martingale since $e^{2b_0}-1=\theta$.
By Cauchy--Schwarz and optional sampling at the bounded
stopping time $\sigma_t=\tau\wedge t$,
\[
\begin{aligned}
 \bigl(\E[e^{b_0N_{\sigma_t}}]\bigr)^2
 &\le \E[e^{2b_0N_{\sigma_t}-\theta\sigma_t}]
      \E[e^{\theta\sigma_t}]\\
 &=\E[e^{\theta\sigma_t}]
 \le\E[e^{\theta\tau}]
 \le 1+\frac{4\theta}{c}.
\end{aligned}
\]
Since $N_{\sigma_t}\uparrow N_\tau=N$ as $t\to\infty$,
monotone convergence gives
\[
 \E[e^{b_0N}]
 =\lim_{t\to\infty}\E[e^{b_0N_{\sigma_t}}]
 \le\sqrt{1+\frac{4\theta}{c}}.
 \qedhere
\]
\end{proof}

\begin{proposition}\label{prop:explicit-cutoff}
Let $m=|\U\setminus A|=2d-k$ and let $T$ be the mean forward
holding time in \eqref{eq:rho-k}. With $c$, $\theta$ and $b_0$
as in \eqref{eq:cutoff-moment-constants}, set
\[
\begin{aligned}
 R_q &= e^{b_0/2},
 & M_0 &= \frac{2c}{b_0}\sqrt{1+\frac{4\theta}{c}},\\
 h &= \frac{\arccos(R_q^{-1})}{a},
 & \kappa &= \frac{\pi}{2h},\\
 r &= \frac{k(R_q-1)}{m(R_q+1)},
 & L_0 &= \frac{\log(1/r)}{\delta_*},\\
 M &= 2M_0,
 & d_0 &= \frac{a}{T}.
\end{aligned}
\]
Let $\beta_0$ be the smallest positive exponent with a nonzero
grouped coefficient, as in Theorem~\ref{thm:main}. Then
\begin{equation}\label{eq:cutoff-explicit}
 \beta_0\le E_*:=
 \kappa e^{1+\kappa L_0}
 \log\!\left(\frac{M}{d_0}\right).
\end{equation}
Consequently, the test in Theorem~\ref{thm:main} stops at stage
\[
 \left\lceil\frac{\beta_0}{\delta_*}\right\rceil
 \le \left\lceil\frac{E_*}{\delta_*}\right\rceil=:n.
\]
The finite window of radius $n+1$ in
Proposition~\ref{prop:jets} determines all grouped coefficients
with $0<\beta\le E_*$.
\end{proposition}

\begin{proof}
\emph{Coefficient and strip bounds.}
For a power series $f$ in $z$, set
\[
 A_r(f)=\sum_{\nu\in\mathbb N_0^{\U\setminus A}}
 \bigl|[z^\nu]f\bigr|r^{|\nu|}.
\]
The Cauchy product gives $A_r(fg)\le A_r(f)A_r(g)$.
Since $m\ge k$,
\[
 0<r\le\frac{mr}{k}
 =\frac{R_q-1}{R_q+1}<1.
\]
In the geometric expansion of $1/D(z)$, all coefficients
of total degree $j$ have sign $(-1)^j$. So
\eqref{eq:normalized} gives
\[
\begin{aligned}
 \sum_{u\in\U}A_r(q_u(z))
 &=(k+mr)A_r(1/D)\\
 &=\frac{k+mr}{k}
   \sum_{j\ge0}\left(\frac{mr}{k}\right)^j\\
 &=\frac{k+mr}{k-mr}
 =R_q.
\end{aligned}
\]
For $j\ge1$,
\[
\begin{aligned}
 \sup_{\|q\|_1\le R_q}
 \sum_{\mathbf u\in\U^j}\prod_{h=1}^j|q_{u_h}|
 &=\sup_{\|q\|_1\le R_q}\|q\|_1^j
 =R_q^j,\\
 \sum_{\mathbf u\in\U^j}
 A_r\!\left(\prod_{h=1}^j q_{u_h}(z)\right)
 &\le\left(\sum_{u\in\U}A_r(q_u(z))\right)^j
 =R_q^j.
\end{aligned}
\]
Since $\|X(\mathbf u)\|_1\le j$ for $\mathbf u\in\U^j$
and $T_{\rm r}^{-1}=c$, \eqref{eq:word-series} and
Lemma~\ref{lem:explicit-moments} give
\[
\begin{aligned}
 &\max\!\left\{
   \sup_{\|q\|_1\le R_q}\|V(q)\|_1,\,
   \sum_{i=1}^d A_r\bigl(V_i(q(z))\bigr)
 \right\}\\
 &\qquad\le c\sum_{j\ge1}j\Prob(N=j)R_q^j\\
 &\qquad=c\E[NR_q^N]
 =c\E[Ne^{b_0N/2}]\\
 &\qquad\le\frac{2c}{b_0}\E[e^{b_0N}]
 \le M_0.
\end{aligned}
\]
As in Lemma~\ref{lem:analytic}, this summable majorant
ensures uniform convergence of \eqref{eq:word-series} on
$\{\|q\|_1\le R_q\}$ and holomorphy of its sum on
$\{\|q\|_1<R_q\}$.

For $\lambda=x+iy$ with $|y|\le h$, since
$|y\ell\cdot u|\le a|y|\le ah=\arccos(R_q^{-1})<\pi/2$,
\[
\begin{aligned}
 \left|\sum_{u\in\U}e^{\lambda\ell\cdot u}\right|
 &\ge\Re\sum_{u\in\U}e^{\lambda\ell\cdot u}\\
 &=\sum_{u\in\U}e^{x\ell\cdot u}\cos(y\ell\cdot u)\\
 &\ge\cos(ay)\sum_{u\in\U}e^{x\ell\cdot u}>0.
\end{aligned}
\]
Hence, by \eqref{eq:tilt},
\[
 \|q(\lambda)\|_1
 =\frac{\sum_{u\in\U}e^{x\ell\cdot u}}
        {\left|\sum_{u\in\U}e^{\lambda\ell\cdot u}\right|}
 \le\frac{1}{\cos(ay)}
 \le\frac{1}{\cos(ah)}
 =R_q,
\]
with $\|q(\lambda)\|_1<R_q$ whenever $|y|<h$.
Thus $\Psi(\lambda):=F(q(\lambda))-F(q^\infty)$
is holomorphic on $\{|\Im\lambda|<h\}$ and continuous on
$\{|\Im\lambda|\le h\}$.

Since $v_\ell(0)=0$ by symmetry and
$|F(q)|\le\|\ell\|_\infty\|V(q)\|_1\le\|V(q)\|_1$,
the speed bound in the proof of Theorem~\ref{thm:main}
and Remark~\ref{rem:limiting-speed} give
\begin{equation}\label{eq:cutoff-nontrivial-lower}
\begin{gathered}
 0<apc\le d_0=\frac{a}{T}
 =v_\ell(\infty)=|\Psi(0)|\le M_0<M,\\
 |\Psi(\lambda)|\le M_0+d_0\le M,
 \qquad |\Im\lambda|\le h.
\end{gathered}
\end{equation}

\emph{The exponent bound.}
Set $x_0=L_0+\kappa^{-1}$. For $\Re\lambda=x_0$,
\[
 |z(\lambda)^\nu|
 =e^{-x_0\nu\cdot\delta}
 \le e^{-L_0\nu\cdot\delta}
 \le e^{-L_0\delta_*|\nu|}
 =r^{|\nu|}.
\]
Since $A_r(F(q(z)))\le M_0$, absolute convergence permits
grouping by $\beta=\nu\cdot\delta$. With the grouped
coefficients of Theorem~\ref{thm:main},
\[
 \Psi(\lambda)
 =\sum_{\nu\ne0}[z^\nu]\bigl(F(q(z))\bigr)
    e^{-\lambda\nu\cdot\delta}
 =\sum_{\beta\ge\beta_0}C_\beta e^{-\lambda\beta}.
\]
Hence
\[
\begin{aligned}
 \sup_{|y|\le h}|\Psi(x_0+iy)|
 &\le\sum_{\beta\ge\beta_0}|C_\beta|e^{-x_0\beta}\\
 &\le e^{-\beta_0/\kappa}
      \sum_{\beta\ge\beta_0}|C_\beta|e^{-L_0\beta}\\
 &\le e^{-\beta_0/\kappa}
      \sum_{\nu\ne0}r^{|\nu|}
      \bigl|[z^\nu]F(q(z))\bigr|\\
 &\le M_0e^{-\beta_0/\kappa}.
\end{aligned}
\]
On the closed half-strip
$\{\lambda=x+iy:x\le x_0,\ |y|\le h\}$, define
\[
 f(\lambda)=\frac{\Psi(\lambda)}{M}
 \exp\!\left(\frac{\beta_0}{\kappa}
 e^{\kappa(\lambda-x_0)}\right).
\]
For $\lambda=x+iy$,
\[
 |f(x+iy)|
 =\frac{|\Psi(x+iy)|}{M}
 \exp\!\left(
   \frac{\beta_0}{\kappa}
   e^{\kappa(x-x_0)}\cos(\kappa y)
 \right).
\]
Since $\kappa h=\pi/2$, \eqref{eq:cutoff-nontrivial-lower}
and the preceding estimate give
\[
\begin{aligned}
 \sup_{x\le x_0}|f(x\pm ih)|
 &=\frac{1}{M}\sup_{x\le x_0}|\Psi(x\pm ih)|
 \le1,\\
 \sup_{|y|\le h}|f(x_0+iy)|
 &\le\frac{e^{\beta_0/\kappa}}{M}
      \sup_{|y|\le h}|\Psi(x_0+iy)|
 \le\frac{M_0}{M}\le1.
\end{aligned}
\]
For $R>0$, the maximum modulus principle on
$[-R,x_0]+i[-h,h]$ yields
\[
\begin{aligned}
 \frac{d_0}{M}
 \exp\!\left(\frac{\beta_0}{\kappa}e^{-\kappa x_0}\right)
 &=|f(0)|\\
 &\le\max\!\left\{
   1,\sup_{|y|\le h}|f(-R+iy)|
 \right\}\\
 &\le\exp\!\left(
   \frac{\beta_0}{\kappa}e^{-\kappa(R+x_0)}
 \right)
 \xrightarrow[R\to\infty]{}1.
\end{aligned}
\]
Consequently,
\[
 \beta_0
 \le\kappa e^{\kappa x_0}\log\!\left(\frac{M}{d_0}\right)
 =\kappa e^{1+\kappa L_0}\log\!\left(\frac{M}{d_0}\right)
 =E_*.
\]
Finally, if $0<\nu\cdot\delta\le E_*$, then
\[
 |\nu|\le\frac{\nu\cdot\delta}{\delta_*}
 \le\frac{E_*}{\delta_*}\le n.
\]
Hence Proposition~\ref{prop:jets} and \eqref{eq:group-main} give
\[
 C_\beta
 =\sum_{\nu\cdot\delta=\beta}[z^\nu]F(q(z))
 =\sum_{\nu\cdot\delta=\beta}
   [z^\nu]\bigl(\ell\cdot W_n(z)\bigr)
 =C_\beta^{(n)},
 \qquad 0<\beta\le E_*.
 \qedhere
\]
\end{proof}

\begin{remark}
As in Corollary~\ref{cor:norm}, we test for eventual monotonicity
of the Euclidean speed using $G(q)=\sum_{i=1}^d V_i(q)^2$,
which satisfies
\[
 G(q(\lambda))=\|V(q(\lambda))\|_2^2,\qquad \lambda\ge0.
\]
By the Cauchy product and the bounds in the proof of
Proposition~\ref{prop:explicit-cutoff},
\[
\begin{aligned}
 A_r\bigl(G(q(z))\bigr)
 &\le\sum_{i=1}^d A_r\bigl(V_i(q(z))\bigr)^2\\
 &\le\left(\sum_{i=1}^d A_r\bigl(V_i(q(z))\bigr)\right)^2
 \le M_0^2,\\
 \sup_{|\Im\lambda|\le h}|G(q(\lambda))|
 &\le\sup_{\|q\|_1\le R_q}\|V(q)\|_1^2
 \le M_0^2.
\end{aligned}
\]
Set
\[
 d_G=G(q^\infty),
 \qquad \Psi_G(\lambda)=G(q(\lambda))-d_G.
\]
By symmetry, the velocity vanishes at zero bias, so
$\Psi_G(0)=-d_G$. Since the vectors in $A$ are orthonormal
and $ka^2\le1$, \eqref{eq:cutoff-nontrivial-lower} and
Remark~\ref{rem:limiting-speed} give
\[
\begin{aligned}
 d_G
 &=\left\|\frac{1}{kT}\sum_{u\in A}u\right\|_2^2
 =\frac{1}{kT^2},\\
 0&<(apc)^2\le\left(\frac{a}{T}\right)^2
 \le d_G\le M_0^2.
\end{aligned}
\]
Since $[z^0]G(q(z))=d_G$,
\[
\begin{aligned}
 A_r\bigl(G(q(z))-d_G\bigr)
 &=A_r\bigl(G(q(z))\bigr)-d_G
 \le M_0^2,\\
 \sup_{|\Im\lambda|\le h}|\Psi_G(\lambda)|
 &\le M_0^2+d_G
 \le 2M_0^2.
\end{aligned}
\]
Applying the argument of Proposition~\ref{prop:explicit-cutoff}
to $\Psi_G$ yields the exponent bound
\eqref{eq:cutoff-explicit} with
\[
 M=2M_0^2,\qquad d_0=d_G=\frac{1}{kT^2}.
\]
\end{remark}

\section{The critical quadratic coefficient of the restricted walk for \texorpdfstring{$k=1$}{k=1}}
\label{sec:axis-quadratic}

For the restricted walk of Theorem~\ref{thm:oriented}, suppose
$k=1$ and $b/a=\rho_1$. Use the notation of
\eqref{eq:oriented-quadratic-split} and write $h=1-p$.
In the state order $0,1$, the one-bit chain has weights $(h,p)$,
and $\det\mathcal H=\mu p$, $\operatorname{tr}\mathcal H=1+\mu$.
The first term in \eqref{eq:oriented-quadratic-split} is determined by
the Gram determinant of $\one,w$ for the weighted inner product
$\langle f,\mathcal H^{-1}g\rangle$. Indeed, since
$T=\langle\one,\mathcal H^{-1}\one\rangle$ and
$T_1=-\langle\one,\mathcal H^{-1}w\rangle$,
\[
T\langle w,\mathcal H^{-1}w\rangle-T_1^2
=\det\!\left[
 \begin{pmatrix}1&1\\w(0)&w(1)\end{pmatrix}
 \operatorname{diag}(h,p)\mathcal H^{-1}
 \begin{pmatrix}1&w(0)\\1&w(1)\end{pmatrix}
 \right]
=\frac{ph\,(w(0)-w(1))^2}{\det\mathcal H}.
\]
The one-bit values of $g,T$ from the proof of
Theorem~\ref{thm:oriented} give
\[
w(0)-w(1)=pg(0)+hg(1)
=\frac{\mu+1}{\mu}+\frac hp
=\frac{\mu+p}{\mu p},
\qquad
T=\frac{\mu+h}{\mu p}.
\]
Substituting these values into the Gram determinant gives
\[
\frac{T_1^2-T\langle w,\mathcal H^{-1}w\rangle}{T^3}
=-\frac{ph\,(w(0)-w(1))^2}{T^3\det\mathcal H}
=-\frac{ph(\mu+p)^2}{(\mu+h)^3}.
\]

For the centered term, the two-state determinant and adjugate
identities give
\[
\begin{aligned}
\det P
&=\det\mathcal H+\mu\operatorname{tr}\mathcal H+\mu^2
=\mu(2\mu+1+p),\\
\operatorname{adj}(P)g
&=\bigl((\operatorname{tr}P)\mathrm{Id}-P\bigr)g
=\bigl((1+2\mu)\mathrm{Id}-\mathcal H\bigr)g
=(1+2\mu)g-\one.
\end{aligned}
\]
At the critical value $\gamma=1-\rho_1$, \eqref{eq:rho-k} gives
$\langle g,g\rangle-\gamma T^2
=\langle g,Bg\rangle/p=g(1)^2=1/p^2$.
Using $P^{-1}=\operatorname{adj}(P)/\det P$ and
$\langle\one,g\rangle=T$, we obtain
\[
J-\gamma TI
=\langle g-\gamma T\one,P^{-1}g\rangle
=\frac{(1+2\mu)(\langle g,g\rangle-\gamma T^2)-(1-\gamma)T}{\det P}
=\frac{(1+2\mu)/p^2-\rho_1T}{\mu(2\mu+1+p)}.
\]

Finally, the explicit value of $\rho_1$ gives
\[
\rho_1T=\frac{\mu^2-ph}{\mu p(\mu+h)},\qquad
\frac{\sigma^2}{T^2}(J-\gamma TI)
=\frac{ph}{(\mu+h)^3}
 \frac{\mu(1+2\mu)(\mu+h)-p(\mu^2-ph)}{m(2\mu+1+p)}.
\]
Since $1-p=h$, the numerator in the last fraction is
$hp^2+h\mu+3h\mu^2+2\mu^3$. Combining the two terms in
\eqref{eq:oriented-quadratic-split} yields
\begin{equation}\label{eq:axis-exact-quadratic}
[\varepsilon^2]\frac{U(\varepsilon)}a
=-\frac{ph}{(\mu+h)^3}
\left[(\mu+p)^2+
\frac{hp^2+h\mu+3h\mu^2+2\mu^3}{m(2\mu+1+p)}\right]<0.
\end{equation}
\end{appendices}

\section*{Data availability}
No datasets were generated or analyzed in this theoretical study.

\section*{AI use declaration}
OpenAI's ChatGPT is used as an auxiliary tool for mathematical discussions, editorial revision and checks of references.

\end{document}